\documentclass[12pt,a4]{amsart}
\usepackage[a4paper, left=28mm, right=28mm, top=26mm, bottom=31mm]{geometry}
\usepackage{amsthm,amssymb}
\usepackage[all]{xy}
\usepackage{amsmath}
\usepackage{textcomp}
\usepackage{cases}
\usepackage{here}
\usepackage[dvipdfmx]{graphicx}
\usepackage{amscd}
\usepackage{mathrsfs}
\usepackage{float}
\usepackage{wrapfig}
\usepackage{color}
\usepackage{etoolbox}

\usepackage{aliascnt}
\usepackage{hyperref}
\usepackage{cleveref}

\newtheorem{thm}{Theorem}[section]

\newaliascnt{lem}{thm}
\newtheorem{lem}[lem]{Lemma}
\aliascntresetthe{lem}

\newaliascnt{prp}{thm}
\newtheorem{prp}[prp]{Proposition}
\aliascntresetthe{prp} 

\newaliascnt{clm}{thm}

\aliascntresetthe{clm}

\newaliascnt{cor}{thm}
\newtheorem{cor}[cor]{Corollary}
\aliascntresetthe{cor}

\newaliascnt{con}{thm}

\aliascntresetthe{con}

\theoremstyle{definition}

\newaliascnt{dfn}{thm}
\newtheorem{dfn}[dfn]{Definition}
\aliascntresetthe{dfn}

\newaliascnt{rem}{thm}
\newtheorem{rem}[rem]{Remark}
\aliascntresetthe{rem}

\newaliascnt{exam}{thm}
\newtheorem{exam}[exam]{Example}
\aliascntresetthe{exam}

\newaliascnt{asm}{thm}

\aliascntresetthe{asm}

\crefname{thm}{Theorem}{Theorems}
\crefname{lem}{Lemma}{Lemmas}
\crefname{prp}{Proposition}{Propositions}
\crefname{clm}{Claim}{Claims}
\crefname{cor}{Corollary}{Corollaries}
\crefname{con}{Condition}{Conditions}
\crefname{asm}{Assumption}{Assumptions}
\crefname{dfn}{Definition}{Definitions}
\crefname{rem}{Remark}{Remarks}
\crefname{exam}{Example}{Examples}

\crefname{section}{Section}{Sections}
\crefname{subsection}{Subsection}{Subsections}

\crefname{thm}{Theorem}{Theorems}
\crefname{lem}{Lemma}{Lemmas}
\crefname{prp}{Proposition}{Propositions}
\crefname{clm}{Claim}{Claims}
\crefname{cor}{Corollary}{Corollaries}
\crefname{con}{Condition}{Conditions}
\crefname{asm}{Assumption}{Assumptions}
\crefname{dfn}{Definition}{Definitions}
\crefname{rem}{Remark}{Remarks}
\crefname{exam}{Example}{Examples}

\AtEndEnvironment{thm}{\hfill$\diamond$}
\AtEndEnvironment{lem}{\hfill$\diamond$}
\AtEndEnvironment{prp}{\hfill$\diamond$}
\AtEndEnvironment{clm}{\hfill$\diamond$}
\AtEndEnvironment{cor}{\hfill$\diamond$}
\AtEndEnvironment{con}{\hfill$\diamond$}
\AtEndEnvironment{asm}{\hfill$\diamond$}
\AtEndEnvironment{dfn}{\hfill$\diamond$}
\AtEndEnvironment{rem}{\hfill$\diamond$}
\AtEndEnvironment{exam}{\hfill$\diamond$}

\def\P{\mathbb{P}}
\def\A{\mathbb{A}}

\def\G{\mathbb{G}}
\def\R{\mathbb{R}}
\def\Z{\mathbb{Z}}
\def\Q{\mathbb{Q}}
\def\C{\mathbb{C}}

\def\O{\mathcal{O}}

\def\adm{\mathop{\mathrm{adm}}\nolimits}

\def\BM{\mathop{\mathrm{BM}}\nolimits}

\def\set{\mathop{\mathrm{set}}\nolimits}
\def\Conv{\mathop{\mathrm{Conv}}\nolimits}

\def\pTrop{\mathop{\mathrm{pTrop}}\nolimits}
\def\wtTrop{\mathop{\mathrm{wtTrop}}\nolimits
\def\Gr{\mathop{\mathrm{Gr}}\nolimits}}

\def\pr{\mathop{\mathrm{pr}}\nolimits}
\def\log{\mathop{\mathrm{log}}\nolimits}

\def\semialg{\mathop{\mathrm{semi-alg}}\nolimits}

\def\GL{\mathop{\mathrm{GL}}\nolimits}

\def\pr{\mathop{\mathrm{pr}}\nolimits}
\def\Id{\mathop{\mathrm{Id}}\nolimits}

\def\Gr{\mathop{\mathrm{Gr}}\nolimits}

\def\relint{\mathop{\mathrm{rel.int}}\nolimits}

\def\Span{\mathop{\mathrm{Span}}\nolimits}

\def\supp{\mathop{\mathrm{supp}}\nolimits}

\def\Spec{\mathop{\mathrm{Spec}}\nolimits}

\def\Hom{\mathop{\mathrm{Hom}}\nolimits}

\def\Trop{\mathop{\mathrm{Trop}}\nolimits}

\def\Gr{\mathop{\mathrm{Gr}}\nolimits}

\numberwithin{equation}{section}
\numberwithin{figure}{section}

\makeatletter
\DeclareRobustCommand{\genericinterval}[2]{%
 \@ifstar{\genericinterval@star{#1}{#2}}{\genericinterval@nostar{#1}{#2}}}
  \newcommand{\genericinterval@star}[4]{\mathopen{}\mathclose{\left#1#3,#4\right#2}}
   \newcommand{\genericinterval@nostar}[4]{\mathopen{#1}#3,#4\mathclose{#2}}

        \makeatother

\begin{document}
\title[Weighted tropicalizations of semi-algebraic chains]{Weighted tropicalizations of semi-algebraic chains}
\author{Ryota Mikami}
\address{Institute of Mathematics, Academia Sinica, Astronomy-Mathematics Building, No.\ 1, Sec.\ 4, Roosevelt Road, Taipei 10617, Taiwan.}
\email{ryotamikamimath467jhoiv9dhk3@gmail.com}
\date{\today}

\begin{abstract}
Tropicalizations of complex algebraic varieties are defined as logarithmic limit sets. 
They are equipped with natural weights satisfying the balancing condition, and hence are tropical varieties.
The aim of this paper is 
to generalize weighted tropicalizations to semi-algebraic chains in general position.
For this purpose, we study the behavior of semi-algebraic subsets near toric boundaries.
\end{abstract}

\maketitle

\setcounter{tocdepth}{1}
\tableofcontents
\section{Introduction}
\subsection{Main results}
The \emph{tropicalization} $\Trop (X) \subset \R^n$ of an irreducible complex algebraic subvariety 
$X \subset (\C^{\times})^n$
is defined as the logarithmic limit set, i.e., 
$$\Trop(X ) := \lim_{\epsilon \to 0} -\epsilon \log \lvert X  \rvert  ,$$
where for $\epsilon >0$, 
  we put 
$$-\epsilon \log \lvert \cdot \rvert \colon  (\C^{\times})^n 
   \ni (z_1,\dots,z_{n})
   \mapsto 
   (-\epsilon \log \lvert z_1 \rvert, \dots, -\epsilon \log \lvert z_{n}\rvert ) 
   \in  \R^n. $$
The tropicalization $\Trop (X)$ is a finite union of cones of dimension $\dim X$.
It is equipped with \emph{weights}, an integer for each cone of maximal dimension.
These weights satisfy the \emph{balancing condition},
and hence define a \emph{tropical variety},
a central object in  tropical geometry.
See  \cite{Gub13}, \cite{GRW16}, \cite{GRW17}, \cite{Jon16}, \cite{MS15} for (weighted) tropicalizations of algebraic varieties.
The main aim of this paper is 
 to generalize the weighted tropicalizations to semi-algebraic chains in general position in $(\C^{\times})^n$.

Semi-algebraic subsets in $(\C^{\times})^n$ are defined by inequalities of real polynomials.
They form an o-minimal structure,
and satisfy nice properties, e.g., semi-algebraic triangulations. 
Tropicalizations of semi-algebraic subsets of $(\C^{\times})^n$
are defined similarly as logarithmic limit sets.
They are finite unions of  cones of possibly smaller dimensions.
See 
\cite{Ale13}, \cite{JSY22}, \cite{BT26} for tropicalizations of semi-algebraic sets.
Tropicalizations of semi-algebraic subsets  
 are used  to study, for example, scattering amplitudes (canonical forms and positive geometry). See  \cite{Lam24}, \cite{Lam26}, \cite{AT26}.

Semi-algebraic chains are more flexible than complex algebraic subvarieties. 
Their weighted tropicalizations will not be defined as 
integer-valued chains, 
but as \emph{tropical $(p,q)$-chains}, introduced by 
Itenberg-Katzarkov-Mikhalkin-Zharkov (\cite{IKMZ19}).
Weighted tropicalizations of $d$-dimensional varieties 
(more generally, tropical varieties of dimension $d$)
 can be considered
  as tropical $(d,d)$-cycles of a special kind. 
 The balancing condition is equivalent to
 the closedness (i.e., the triviality of the boundaries) of chains.
 Lifts of certain tropical $(p,q)$-chains to topological chains 
are used in the study of e.g., mirror symmetry, Gamma conjecture. 
 See \cite{AGIS20},  \cite{CBM14}, \cite{Hic20},  \cite{Mat21a},
\cite{Mat21b}, \cite{Mik19},  \cite{MR20}, \cite{RS20}, \cite{Wan25}, \cite{Yam24}, \cite{Yam26}.

We shall use \emph{admissible} semi-algebraic chains in the sense of 
Hanamura-Kimura-Terasoma (\cite{HKT15})
as the formulation of semi-algebraic chains in general position. 
For example, 
 every complex algebraic cycle in $(\C^{\times})^n$
 is admissible (\Cref{algebrac varieties are admissble:label}).

 The following is the main result in this paper.

\begin{thm}\label{main theorem weighted tropicalizations:label}
For $r \in \Z_{\geq 0}$,
there is a morphism 
$$ \wtTrop \colon C_r^{\semialg, \BM, \adm} ((\C^{\times})^n ; \Q)
   \to  \bigoplus_{p+q=r} C_{p,q}^{\Trop, \BM} (\R^n ; \C)$$
   generalizing weighted tropicalizations of algebraic cycles, 
  where
  $C_r^{\semialg, \BM ,\adm} ((\C^{\times})^n ; \Q)$ is 
  the space of admissible semi-algebraic ``Borel-Moore'' chains, 
  and 
  $C_{p,q}^{\Trop, \BM} (\R^n ; \C)$ is the space of 
    tropical ``Borel-Moore'' $(p,q)$-chains.  
\end{thm}

In a companion paper (\cite{M21}), 
using the relation of tropical and complex holomorphic forms, 
we prove the following.
\begin{prp}[{\cite[Proposition 7.2]{M21}}]\label{compatibility of phase tropicalization and boundary maps}
  The map $\wtTrop$ is compatible with the boundary maps, i.e., for an admissible semi-algebraic chain $\gamma$ whose boundary $\partial \gamma$ is also admissible, 
  we have 
  $$\wtTrop ( \partial  \gamma) = \partial  (\wtTrop (\gamma) ).$$
\end{prp}

In particular, weighted tropicalizations of admissible semi-algebraic cycles (i.e., closed chains)
are closed, i.e., satisfy a generalization of the balancing condition.

\begin{rem}
Weighted tropicalizations give a morphism from singular to tropical homology groups
for Sch\"{o}n compact varieties, 
see \cite[Section 7]{M21}.
\end{rem}

\subsection{Constructions}
In this subsection, we shall explain the main idea of 
 our construction 
 of weighted tropicalizations of admissible semi-algebraic chains.

 \begin{rem}\label{intro weight alg var:label}
 Weights of tropicalizations of complex algebraic varieties 
 can be computed by intersection multiplicities with torus orbits.
 By the residue formula, 
 they can be computed by 
   integrals of logarithmic differentials on products of boundaries of disks near intersections with torus orbits.
 For example, 
 when $\overline{X} = T_{\Sigma} = \P^1$,
 we have 
    $$ 
     \overline{X} \cdot O(\R_{\geq 0}) 
     = \int_{\partial D}  \frac{1}{2 \pi} d \theta,$$
  where $\R_{\geq 0} $  is the cone corresponding to $0 \in \P^1$,
   $\partial D$ is the boundary of the unit disk $D$
  with center $0$,
    and we use polar coordinates $z =r e^{i \theta}$.
 \end{rem}

 Weighted tropicalizations of admissible semi-algebraic chains
 are defined by similar integrals, 
 but using subsets of certain compactifications instead of $\partial D$.

 For a fan $\Sigma$ in $\R^n$, 
 we consider a  partial compactification
 $$ (\C^{\times})^n = \R_{>0}^n \times (S^1)^n \subset T_{\Sigma} (\R_{>0}) \times (S^1)^n , $$
 where $T_{\Sigma} (\R_{>0})$
  is the non-negative part of the real toric variety $T_{\Sigma}(\R)$,
  i.e., the closure of $\R_{>0}^n$ in $T_{\Sigma}(\R)$.
  For a cone $\sigma \in \Sigma$, we put $O(\sigma) (\R_{>0}) \subset T_{\Sigma} (\R_{>0})$  the corresponding orbit.
We have a natural map 
$$  T_{\Sigma} (\R_{>0}) \times (S^1)^n
    \twoheadrightarrow 
    T_{\Sigma} (\C),$$
whose fibers  on $O(\sigma)(\C)$ ($\sigma \in \Sigma$) are $(S^1)^{\dim \sigma}$.
These extra $(S^1)^{\dim \sigma}$ are needed to generalize $\partial D$ in \Cref{intro weight alg var:label}.

A semi-algebraic subset $W \subset (\C^{\times})^n$ of dimension $d$
is called \emph{simple near a stratum $O(\sigma) (\R_{>0}) \times (S^1)^n$} 
roughly speaking, 
if  $W$
``looks like''
$\exp (- \sigma) \times U_\sigma$
near $O(\sigma) (\R_{>0}) \times (S^1)^n$ 
for some semi-algebraic set $U_\sigma $
 modulo certain semi-algebraic subsets, 
where we put 
$$ \exp (- \cdot ) \colon \R^n  \ni (x_i)_i \mapsto (\exp (-x_i))_i \in \R_{>0}^n .$$
See 
\Cref{dfn like the excep cone:label} for the precise definition.

The following is the key result in the construction of weighted tropicalizations.

\begin{thm}\label{intro thm excep cones:label}
Let $V \subset (\C^{\times})^n $ be a closed semi-algebraic subset.
Then 
there is
   a unimodular  fan  $\Sigma$ in $\R^n$ 
   such that
   the closure $\overline{V}$ in $T_{\Sigma}(\R_{>0}) \times (S^1)^n $ is compact, 
   and 
   for a cone $\sigma \in \Sigma$, 
   the semi-algebraic set 
   $V$ is a finite disjoint union of semi-algebraic subsets 
      simple near a stratum $O(\sigma) (\R_{>0}) \times (S^1)^n$.
\end{thm}

We define weighted tropicalizations
 using \Cref{intro thm excep cones:label} and certain (logarithmic) integrals on semi-algebraic chains in $O(\sigma) (\R_{>0}) \times (S^1)^n$
 (like ``$U_\sigma$'').
 See Section \ref{subsection overview of semi-algebraic construction} for the precise definition.

\begin{rem}
  The usual tropicalizations lose information about $(S^1)^n$.
  \emph{Phase (or complex) tropicalizations} are variants of tropicalizations keeping information about $(S^1)^n$.
They are defined as 
$$ \pTrop (V) :=  \lim_{\epsilon \to 0} 
(- \epsilon \log, \Id_{(S^1)^n}) (V)
\subset \R^n \times (S^1)^n ,$$ 
where for $\epsilon >0$, 
 we put 
 $$ (- \epsilon \log, \Id_{(S^1)^n}) 
 \colon (\C^{\times})^n  \cong 
    \R_{>0}^n \times (S^1)^n
     \to 
    \R^n \times (S^1)^n .$$
 Phase tropicalizations of complex algebraic varieties
 are much closer to complex algebraic varieties 
    than tropicalizations.
In particular, they have nice topological properties in some cases.
  See \cite{Mik05}, \cite{NS13}, \cite{KZ18}, \cite{KN21} for phase tropicalizations.
  Our \Cref{intro thm excep cones:label} can be considered as 
   a result on the structure of phase tropicalizations (modulo smaller dimensional parts). We do not go into details in this paper.
 \end{rem}

 \begin{rem}
To see the absolute convergence of logarithmic integrals in definition of weighted tropicalizations, 
we will use results of
Hanamura-Kimura-Terasoma (\cite{HKT15}, \cite{HKT25}). 
This is why we adopt their admissibility as ``general position''.
 \end{rem}

\begin{rem}
This paper is based on the appendix of the first draft of a paper 
\cite{M21} 
but there are many changes, including notations, formulations, proofs.
\end{rem}

The organization of this paper is as follows.
In \cref{sectrop}, we recall non-negative parts of toric varieties, and discuss some partial compactifications of complex algebraic tori.
In \cref{subsec;trop;Ber}, 
we recall 
tropicalization of algebraic varieties.
In \cref{sec;trocoho;troK}, we recall tropical chains.
In \cref{sec:o_minimal_geometry}, 
we recall semi-algebraic geometry. 
In \cref{section admissible and logarithmic integrals}, 
we recall Hanamura, Kimura, Terasoma's works on allowable and admissible semi-algebraic subsets and logarithmic integrals on them (\cite{HKT15}, \cite{HKT25}). 
In \cref{subsection overview of semi-algebraic construction},
we introduce weighted tropicalizations of admissible semi-algebraic chains.
In \cref{subsec partial phasa tropicalizations}, 
we prove \Cref{intro thm excep cones:label}.

\subsection*{Acknowledgements}
Many parts of this paper are based on my research when I was a doctoral student.
I would like to express my sincere thanks to my adviser Tetsushi Ito for  invaluable advice and persistent support.
I worked on the remaining parts of this paper as a postdoctoral researcher at Academia Sinica.  
I also deeply thank my mentors Yuan-Ping Lee and Adeel Ahmad Khan for their kind encouragement and helpful advice.
I thank Helge Ruddat for his comments on related works.
When I was a doctoral student, 
I was supported  by JSPS KAKENHI Grant Number 18J21577.
I am currently supported by
the National Science and Technology Council under grant number NSTC 112-2628-M-001-006.
 I gratefully acknowledge the support of Kyoto University, Academia Sinica, and the National Science and Technology Council.

\section*{AI declaration}
AI (ChatGPT-6.3 Astra) was used to check and fix some errors and improve English.

\section{The non-negative parts of toric varieties}\label{sectrop}
In this section, we 
briefly recall the \emph{non-negative parts} of toric varieties.
The non-negative parts are partial compactifications of $\R_{>0}^n$. 
They are homeomorphic to 
  tropical toric varieties
  in the sense of Kajiwara-Payne
  (\cite{Pay09},  \cite{Rab12}), 
  which are partial compactifications of $\R^n$, 
  by extensions of component-wise $- \log \colon \R_{>0}^n \cong \R^n$.
  We will use the non-negative parts  to give partial compactifications of  $(\C^{\times})^n \cong \R_{ >0 }^n \times (S^1)^n$. 
  See  \cite{CLS11} for toric geometry.

In this paper, 
   for a $\Z$-module $L$ and a commutative ring $A$, 
   we put $L_A := L \otimes_\Z A$.
   Let $M$ be a free $\Z$-module of rank $n$, and  $N:= \Hom_{\Z} (M,\Z)$.
In this paper, \emph{cones} in Euclidean spaces (e.g., $N_\R$) mean strongly convex rationally polyhedral cones.
 Let $\Sigma$ be a fan in $N_\R$.
  We put $\Sigma_i \subset \Sigma$ the subset of cones of dimension $i$.
  We call the union
  $$\lvert \Sigma \rvert := 
  \bigcup_{\sigma \in\Sigma} \sigma  \subset N_\R $$
  the \emph{support} of $\Sigma$.
  We say that $\Sigma$ is a \emph{fan structure} of $\lvert \Sigma \rvert $.
  A fan $\Sigma'$ is called a \emph{subdivision} or \emph{refinement} of a fan $\Sigma$ 
  if their supports are the same,
   and 
  for any $\sigma'  \in \Sigma'$,
  there exists  $\sigma  \in \Sigma$
  such that $\sigma' \subset  \sigma  .$
  
  We put $T_{\Sigma}$ the toric variety over $\C$ corresponding to $\Sigma$.
   There is a natural bijection between cones $\sigma \in \Sigma$ and torus orbits $O(\sigma)= \Spec \C [M \cap \sigma^{\perp}]$ in $T_{\Sigma}$.
  For a cone $\sigma \subset N_\R$, 
  we put 
  \begin{align*}
  \sigma^{\perp}:= & \{m\in M_\R \mid n(m)=0 \ (n\in \sigma) \}, \\
  \sigma^{\vee}:= &\{m\in M_\R \mid n(m ) \geq 0 \ (n\in \sigma) \}. 
  \end{align*}
  We put $T_{\sigma} = \Spec \C [M \cap \sigma^{\vee}]$ the affine toric variety corresponding to $\sigma$.

  We put $T_{\Sigma}(\R_{>0}) $
  the closure of 
  $$ \Hom (M,\R_{>0}) (\subset \Hom (M, \R^{\times })
      = (\Spec \R [M]) (\R) \subset T_{\Sigma} (\R) )$$
      in $T_{\Sigma} (\R)$, 
  where  $\R_{>0}$ and $\R^{\times}$ are considered as multiplicative groups.
For a cone $\sigma \in \Sigma$,
we put 
\begin{align*}
O(\sigma)(\R_{>0}) :=  &\Hom  (M \cap \sigma^{\perp},\R_{>0})
    \subset \Hom  (M \cap \sigma^{\perp},\R^{\times} ) = O(\sigma) (\R)  ,  \\
T_{\sigma} (\R_{>0}) := &  \Hom  (M \cap \sigma^{\vee},\R_{\geq 0})
    \subset \Hom  (M \cap \sigma^{\vee},\R^{\times} \sqcup \{ 0 \} ) = T_{\sigma} (\R)  , 
\end{align*}
  where 
   $\R_{\geq 0}$
   and 
    $\R^{\times} \sqcup \{ 0 \}$
    are multiplicative monoids,  
    and 
  $ \Hom$ in the second row 
  are the sets  
  of monoid homomorphisms (in particular, invertible elements map to invertible elements (i.e., non-zero elements)).
Then we have 
\begin{align*}
  T_{\Sigma}(\R_{>0})= & \bigsqcup_{\sigma \in \Sigma} O(\sigma)(\R_{>0})
    =  \bigcup_{\sigma \in \Sigma} T_{\sigma} (\R_{>0})
  , \\
  T_{\sigma}(\R_{>0})= & \bigsqcup_{\sigma \supset \tau \in \Sigma} O(\tau)(\R_{>0}).
\end{align*}
The composition with $- \log $ induces 
a homeomorphism from $T_{\Sigma} (\R_{>0})$
to the tropical toric variety $\Trop (T_{\Sigma})$, which is the disjoint union 
 of $\Hom (M \cap \sigma^{\perp}, \R)$ ($\sigma \in \Sigma$).

  \begin{exam}
  For a unimodular cone $\sigma$, 
  the corresponding affine toric variety $T_{\sigma}$ 
  is isomorphic to $\A^{\dim\sigma}\times\G_{m}^{n-\dim\sigma}$,
  and 
  hence we have
  \[
  T_{\sigma}(\R_{>0}) 
   \cong 
   \R_{\geq 0}^{\dim\sigma}\times \R_{>0}^{n-\dim\sigma}.
  \]
  \end{exam}

\begin{rem}
The restriction of 
a toric morphism $\varphi \colon T_{\Sigma'} \to T_{\Sigma}$ 
induces 
a continuous map
$\varphi \colon  T_{\Sigma'} (\R_{>0}) \to T_{\Sigma} (\R_{>0})$.
\end{rem}

\begin{exam}\label{fibration of O(sigma)(R>0) subcone:label}
 Let $\sigma' \subset \sigma \subset N_\R$ be cones
 such that $\relint \sigma' \subset \relint \sigma$.
 Then we have 
 a birational toric morphism 
      $ \varphi \colon T_{\sigma'} \to T_{\sigma}$.
   We get a map 
$\varphi \colon T_{\sigma'} (\R_{>0})\to T_{\sigma}(\R_{>0})$.
Its restriction 
$$O(\sigma')(\R_{>0}) = \Hom( M \cap \sigma'^{\perp},\R_{>0})
 \to O(\sigma)(\R_{>0}) = \Hom( M \cap \sigma^{\perp},\R_{>0})$$
is a trivial $\R^{\dim \sigma - \dim \sigma'}_{>0}$-bundle.
Thus we have 
$$O(\sigma')(\R_{>0}) \cong  \R^{\dim \sigma - \dim \sigma'}_{>0} \times O(\sigma)(\R_{>0}).$$
\end{exam}

We will use the following embedding to define weighted tropicalizations of
   semi-algebraic chains in general position:
\begin{align*}
    (\Spec \C [M]) (\C) =
    \Hom(M,\C^{\times})  
    \cong & \Hom (M ,\R_{>0}) \times \Hom (M,S^1) \\
   \hookrightarrow 
     & T_{\Sigma}(\R_{>0}) \times \Hom (M,S^1),
\end{align*}
where $S^1 \subset \C^{\times}$ is the multiplicative subgroup of absolute value $1$.
Given an isomorphism $M \cong \Z^n$,
we have
$$\Hom(M,\C^{\times}) \cong (\C^{\times})^n \cong \R_{>0}^n \times (S^1)^n$$
by a component-wise map $\C^{\times} \ni  z \mapsto (\lvert z \rvert , \frac{z}{ \lvert z \rvert  }) \in \R_{>0} \times S^1$.
Then the above embedding can be written as 
$$(\C^{\times})^n  \cong \R_{>0}^n \times (S^1)^n 
\hookrightarrow 
   T_{\Sigma}(\R_{>0}) \times (S^1)^n.
    $$
    For a cone $\sigma$, 
we also have a similar embedding 
$(\C^{\times})^n \hookrightarrow 
   T_{\sigma}(\R_{>0}) \times (S^1)^n.$

\begin{rem}\label{projection R>0 to C:label}
We have a natural continuous map 
$$ T_{\Sigma} (\R_{>0}) \times (S^1)^n 
    \twoheadrightarrow T_{\Sigma} (\C)$$
    whose restriction over each $O(\sigma) (\C)$
is a trivial $(S^1)^{\dim \sigma}$-bundle 
\begin{align*}
O(\sigma)(\R_{>0}) \times (S^1)^n 
\cong & \Hom (M \cap \sigma^\perp,\R_{>0}) \times \Hom (M,S^1)\\
\twoheadrightarrow & \Hom (M \cap \sigma^\perp,\R_{>0}) \times \Hom (M \cap \sigma^\perp ,S^1)\\
\cong & \Hom (M \cap \sigma^\perp, \C^\times)
\cong  O(\sigma)(\C),
\end{align*}
($\sigma \in \Sigma$).
For each $\sigma \in \Sigma$, 
we have 
$$O(\sigma)(\R_{>0}) \times (S^1)^n \cong O(\sigma)(\C) \times (S^1)^{\dim \sigma}.$$
This extra $(S^1)^{\dim \sigma}$
is needed to define 
weighted tropicalizations.
\end{rem}

\begin{rem}\label{general facts concerning phase trop'n:label}
For convenience, we give a general remark.
Let $V \subset \R_{>0}^n \times (S^1)^n$ be a subset.
\begin{itemize}
 \item  
 For a cone 
$\sigma \subset \R^n$
and a face
 $\tau \subset \sigma$,
 we have 
$$ \overline{\overline{V} \cap (O(\tau)(\R_{>0})
 \times (S^1)^n )} \cap (O(\sigma )(\R_{>0}) \times (S^1)^n )
  \subset \overline{V } \cap (O(\sigma ) (\R_{>0}) \times (S^1)^n ),$$
  where overlines are closures in $T_{\sigma} (\R_{>0}) \times (S^1)^n$.
  \item 
Let $\sigma,\sigma'$ be cones in $\R^n$ satisfying 
    $\relint \sigma' \subset \relint \sigma$.
  Under the homeomorphism in \Cref{fibration of O(sigma)(R>0) subcone:label}, 
  we have 
$$ \overline{V}^{\sigma'} \cap (O(\sigma')(\R_{>0}) \times (S^1)^n ) 
   \subset \R_{>0}^{\dim \sigma - \dim \sigma'} \times (\overline{V} \cap ( O(\sigma)(\R_{>0}) \times (S^1)^n ) ),$$
\end{itemize}
where $\overline{V}^{\sigma'}$ is the closure in 
   $ T_{\sigma'} (\R_{>0}) \times (S^1)^n$.
\end{rem}

Similarly, we will also consider 
partial compactifications 
$ T_{\Sigma} (\R_{>0})\times \R^m$
of $\R_{>0}^n \times \R^m $
($m \in \Z_{\geq 0}$).

\section{Tropicalizations of complex algebraic varieties}\label{subsec;trop;Ber}

The aim of this paper is 
to generalize weighted tropicalizations of 
complex algebraic varieties
to  semi-algebraic chains in general position. 
In this section, 
we briefly recall 
\emph{tropicalizations} of complex algebraic varieties 
(Subsection \ref{subsec subsec;trop;Ber}), 
and discuss their \emph{weights} using \emph{tropical} and \emph{Sch\"{o}n compactifications} (Subsection \ref{subsec;trop;triv;val}).

Let $M$ be a free $\Z$-module of rank $n$, and  $N:= \Hom_{\Z} (M,\Z)$.

\subsection{Tropicalizations of complex algebraic varieties}\label{subsec subsec;trop;Ber}
We shall briefly recall \textit{tropicalizations} of complex algebraic varieties.
See \cite{Jon16}, \cite{Gub13}, \cite{GRW16}, \cite{GRW17}  for details.

Let $X \subset \G_m^n= \Spec \C [M]$ be a closed algebraic variety.
For $\epsilon >0$, 
  we put 
$$-\epsilon \log \lvert \cdot \rvert \colon  \G_m^n(\C)
 \cong  \Hom (M , \C^{\times})
 \twoheadrightarrow N_{\R} = \Hom(M  ,\R)$$
the map given by 
  $\varphi \mapsto -\epsilon \log \lvert \cdot \rvert \circ \varphi $, 
  i.e., for a given isomorphism $M  \cong \Z^{n}$, the component-wise map 
$$ (\C^{\times})^{n} \ni 
(x_1,\dots,x_{n})
 \mapsto (-\epsilon \log \lvert x_1 \rvert, \dots, -\epsilon \log \lvert x_{n}\rvert ) 
 \in \R^{n} .$$
We put 
$$\Trop(X ) := \lim_{\epsilon \to 0} 
               -\epsilon \log \lvert X (\C) \rvert  ,$$
the \textit{tropicalization} of $X$,
the subset  of $N_{\R}$ consisting of 
points $x$
such that there exist sequences $\epsilon_1,\dots \in \R_{>0}$
and $y_1,\dots \in X (\C) $
with
 $ \lim_{i \to \infty} \epsilon_i =0$
 and 
 $\lim_{i \to \infty}  -\epsilon_i \log \lvert y_i \rvert =x$.
The tropicalization $\Trop (X)$ is a finite union of $\dim(X)$-dimensional cones. 

Maximal dimensional cones are equipped with weights satisfying the balancing condition.
We recall a definition in the next subsection.

\subsection{Tropical  compactifications}\label{subsec;trop;triv;val}
In this subsection, we shall recall tropical and  Sch\"{o}n compactifications, and recall weights of tropicalizations.
See \cite{Tev07}, \cite{LQ11}, \cite{Gub13} and \cite[Chapter 6]{MS15} for tropical and Sch\"{o}n compactifications.

Let $X \subset \G_m^n=\Spec \C[M]$ be an irreducible closed subvariety of dimension $d$.

\begin{dfn}\label{dfn;trop;cpt}
Let $T_{\Sigma}$ be the smooth toric variety corresponding to 
  a unimodular  fan $\Sigma$ in $N_\R$.
The closure $\overline{X}$ in $T_{\Sigma}$ is
called a \emph{tropical} (resp. \emph{Sch\"{o}n})  \emph{compactification}
if the multiplication map
$$ \G_m^n \times \overline{X} \to T_{\Sigma} $$
is faithfully flat (resp. surjective and smooth), and $\overline{X} $ is proper.
\end{dfn}

\begin{rem}\label{remark on trop cpt Schon:label}
  \begin{itemize}
    \item 
Here for simplicity
 we assume that $T_{\Sigma}$ is smooth. 
 Originally, general toric varieties are used, see \cite{Tev07}.
\item When $\overline{X} $ is Sch\"{o}n, the intersections of $\overline{X}$ and toric divisors form a simple normal crossing divisor of $\overline{X}$.
 \item 
  By faithful flatness, 
   for 
      $\sigma  \in \Sigma$,
we have
$$ d - \dim (\overline{X} \cap O(\sigma))
  = \dim \sigma.  $$
  \end{itemize}
\end{rem}

\begin{thm}[{\cite[Theorem 1.2]{Tev07}}]\label{the existence trop compactn:label}
   There always exists a unimodular fan $\Sigma$ 
   such that the closure $\overline{X}$ in $T_{\Sigma}$
   is a tropical compactification.
\end{thm}

An affine variety $U$ is called a \emph{very affine variety} if there exists a closed immersion $U \to \G_m^r$ to an algebraic torus $\G_m^r$.
In this case, $\O(U)^{\times}/ \C^{\times}$ is a free $\Z$-module of finite rank, 
and we call a morphism $U \to \Spec \C[M']$ to a torus $\Spec \C[M']$ an \emph{intrinsic embedding} if the induced morphism $M' \to \O(U)^{\times}/ \C^{\times}$ is an isomorphism.

The following theorem was proved using resolution of singularities.
\begin{thm}[{Luxton-Qu \cite[Theorem 1.4]{LQ11}}]\label{existence of Schon variety}
 There exist an open subvariety $U \subset X$,
 an intrinsic embedding 
 $U \to \G_m^r$,
 and a unimodular  fan $\Lambda$ in $\R^r$
 such that 
 $\overline{U} \subset T_{\Lambda}$ is Sch\"{o}n compact,
 where $T_{\Lambda}$ is the toric variety corresponding to the fan $\Lambda$.
\end{thm}

\begin{lem}\label{rem;trop;cpt;property}
Let $\overline{X} \subset T_{\Sigma}$  be a 
tropical (resp. Sch\"{o}n) compactification of $X \subset \G_m^n$.
\begin{enumerate}
\item The fan $\Sigma$ is a fan structure of $\Trop(X)\subset N_\R$ \cite[Proposition 2.5]{Tev07}.
\item For any  unimodular refinement $\Sigma'$ of $\Sigma$, the closure of $X$ in $T_{\Sigma'}$ is also 
a tropical (resp. Sch\"{o}n) compactification \cite[Theorem 1.4 and Proposition 2.5]{Tev07}.
\end{enumerate}
\end{lem}

There are several ways to define weighted tropicalizations 
(see e.g., \cite{MS15}, \cite{Gub13}).
We shall recall one using tropical compactifications.
\begin{dfn}\label{def of weights for alg var:label}
Let $\overline{X} \subset T_{\Sigma}$ be a tropical compactification.
For a cone $\sigma \in \Sigma$ of dimension $d$ (i.e., of maximal dimension),
we define 
the weight at $\sigma$
as the sum of intersection multiplicities 
$$\overline{X} \cdot O(\sigma) := \sum_{ p \in \overline{X} \cap O(\sigma) } i(p, \overline{X} \cdot O(\sigma); T_{\Sigma}) \in \Z_{\geq 1}
$$
 \cite[Theorem 6.7.7]{MS15}
 (see \cite[Chapter 7]{Ful98} for intersection multiplicities). 
\end{dfn}
(Recall that by \Cref{remark on trop cpt Schon:label}, $\overline{X} \cap O(\sigma)$ is $0$-dimensional.)

It is known that 
$\Trop(X)$ with these weights satisfies the \emph{balancing condition}, and hence gives a \emph{tropical variety}.

In \Cref{def of weights for alg var:label}, 
weights are defined as positive integers.
In Section \ref{sec;trocoho;troK}, 
we will recall an interpretation of weighted tropicalizations 
as \emph{tropical chains}.
Weighted tropicalizations of semi-algebraic chains in general position
are defined as tropical chains.

\section{Tropical chains}\label{sec;trocoho;troK}
In this section, 
we briefly recall 
\textit{tropical chains}
 introduced by Itenberg-Katzarkov-Mikhalkin-Zharkov \cite{IKMZ19}.
Weighted tropicalizations of semi-algebraic chains in general position
will be given as tropical chains.
See \cite{IKMZ19}, \cite[Section 3]{JSS17}, \cite{MZ13} for tropical chains.

 Let $M$ be a free $\Z$-module of finite rank, 
 and $N:= \Hom (M,\Z)$.
Let $R$ be a commutative ring with unit. 
Recall that for a $\Z$-module $L$, we put $L_R := L \otimes_\Z R$.
Let $\Lambda $ be a  fan in $N_\R$. 
  We put $\Lambda_q \subset \Lambda$ the subset of cones of dimension $q$.

  For $P \in \Lambda$,
we put
$$\Span_R (P) :=\Span_R (P \cap N  )$$ 
the $R$-submodule of $N_{R}$ spanned by $P \cap N$,
and 
$$F_p(P, \lvert \Lambda \rvert ; R ):= 
 \sum_{ P \subset P' \in \Lambda }
      \bigwedge^p \Span_R (P') \subset 
    \bigwedge^p N_{R}$$
($p \in \Z_{\geq 0}$).
 Note that $F_p(P, \lvert \Lambda \rvert ;R )$  does not depend on the fan structure $\Lambda$ of $\lvert \Lambda \rvert $.

 \begin{rem}\label{remark morphism of Fp:label}
  \begin{itemize}
    \item 
  For $P_1,P_2 \in \Lambda$ with $P_2 \subset P_1$, 
  we have a natural morphism 
  $$  i_{P_2 \subset P_1 } \colon F_p(P_1, \lvert \Lambda \rvert  ; R)  
      \hookrightarrow F_p(P_2,\lvert \Lambda \rvert ;R).$$
    \item Let $\Lambda'$ be a refinement of $\Lambda$, 
       and $P' \in \Lambda'$.
       We put $P \in \Lambda$ the cone such that $\relint P' \subset \relint P$.
       Then we have a natural isomorphism 
       $$  F_p(P, \lvert \Lambda \rvert  ; R)  
      \cong F_p(P',\lvert \Lambda' \rvert ;R).$$
  \end{itemize}
 \end{rem}

\begin{dfn}\label{deftrocoho}
\begin{enumerate}
\item For every cone $P \in \Lambda$,
we fix an orientation $[P]  $. 
We put
$$C_{p,q}^{\Trop, \BM}(\Lambda ; R) :=\bigoplus_{P \in \Lambda_q} F_p(P, \lvert \Lambda \rvert ; R)  [P] ,$$
\emph{tropical} ``Borel-Moore'' (i.e., non-compact) \emph{$(p,q)$-chains}. \label{enu:def:tro:coho:fan}
\item  For $P \in \Lambda_q$, 
  we denote the usual boundary
     by $\partial( [P]):=\sum_{P \supset Q \in \Lambda_{q-1}}
      \epsilon_{[P],[Q]} [Q]$ 
     $(\epsilon_{[P],[Q]} \in \{ \pm 1 \})$.
For $v \in F_p(P,\lvert \Lambda \rvert ; R) $, we put
$$\partial(v [P]):= \sum_{P \supset Q \in \Lambda_{q-1}}
    \epsilon_{[P],[Q]} i_{Q \subset P}(v)  [Q]
     \in C_{p,q-1}^{\Trop,\BM} (\Lambda ; R).$$
\item For a refinement $\Lambda'$ of $\Lambda$, 
      we have a natural quasi-isomorphism 
      $$ C_{p,*}^{\Trop,\BM}(\Lambda ; R) \to C_{p,*}^{\Trop,\BM}(\Lambda' ; R)$$
      of complexes given by refinements of cones and isomorphisms in \Cref{remark morphism of Fp:label}.
\item We put $$C_{p,*}^{\Trop,\BM}(\lvert \Lambda \rvert ; R) := \underrightarrow{\lim}_{\Lambda' } C_{p,*}^{\Trop,\BM}(\Lambda' ; R), $$
     where $\Lambda'$ runs through all fan structures of $\lvert \Lambda \rvert$, 
       and their morphisms are refinements of fan structures.
\item We define the \emph{tropical Borel-Moore homology groups} to be
$$H_{p,q}^{\Trop, \BM}(\lvert \Lambda \rvert ; R)
   := H_q(C_{p,*}^{\Trop,\BM}(\lvert \Lambda \rvert ; R),\partial).$$
\end{enumerate}
\end{dfn}

\begin{rem}\label{sheaf theoretic on tropical cohomology:label}
Tropical Borel-Moore homology is isomorphic to homology of $C_{p,*}^{\Trop,\BM}(\Lambda ; R)$. 
We can also use locally finite singular chains instead of non-compact cellular chains.
\end{rem}

We shall recall an interpretation of weighted tropicalizations as tropical chains.
Let $X \subset \G_m^n$ be an irreducible closed subvariety of dimension $d$, 
and $T_{\Sigma}$ the smooth toric variety corresponding to a unimodular fan $\Sigma$
such that the closure  $\overline{X} \subset T_{\Sigma}$ is a tropical compactification.
Recall that 
for a cone $\sigma \in \Sigma_d$ of dimension $d$ (i.e., of maximal dimension),
the weight at $\sigma$ is defined 
as the intersection multiplicity $\overline{X} \cdot O(\sigma)$ (see Subsection \ref{subsec;trop;triv;val}).

For a cone $\sigma \in \Sigma_d$ of dimension $d$, 
we fix an orientation $[\sigma]$ of $\sigma$,
and put
  $$1_{\bigwedge^d \Span_\Z \sigma} \in \bigwedge^{d} \Span_\Z \sigma \cong \Z  $$
   the generator corresponding to the orientation.
Then we get a 
tropical $(d,d)$-chain
$$ 1_{\bigwedge^d \Span_\Z \sigma} [\sigma] \in C_{d,d}^{\Trop,\BM} (\Sigma ; \Z).$$
This does not depend on the choice of the orientation of $\sigma$
because the different choice of the orientation 
multiplies  both 
$1_{\bigwedge^d \Span_\Z \sigma}$ and $ [\sigma] $ by $(-1)$.
We have a tropical $(d,d)$-chain 
$$ \wtTrop (X) := (-1)^{\frac{d(d-1)}{2}} \sum_{\sigma \in \Sigma_d}
     (\overline{X} \cdot O(\sigma)) \cdot 
    1_{\bigwedge^d \Span_\Z \sigma} [\sigma]
     \in C_{d,d}^{\Trop, \BM} (\Sigma ; \Z).$$
It is well-known that $\wtTrop (X)$ is closed
   (i.e., $ \partial (\wtTrop (X)) =0$).
   This is equivalent to the \emph{balancing condition}  of the weights 
      $(\overline{X} \cdot O(\sigma))_{\sigma \in \Sigma_d}$
      (see \cite{MZ13}).

\begin{rem}\label{push tropical chain:label}
Let $M'$ be another free $\Z$-module of finite rank, 
  and $N':= \Hom (M', \Z)$.
  Let $\varphi \colon M \to M'$ be a group homomorphism.
By abuse of notation, we put $\varphi \colon N' \to N$ its dual.
Let $\Lambda'$ be a fan in $N'_\R$ 
   with $\varphi(\lvert \Lambda' \rvert) \subset \lvert \Lambda \rvert$.
For $P' \in \Lambda' $, 
we have a natural morphism 
\begin{align}\label{push forward of Fp}
 \varphi_* \colon 
  F_p(P', \lvert \Lambda' \rvert ; R )
   \to F_p(\varphi (P'), \lvert \Lambda \rvert ; R ), 
\end{align}
given by the $p$-th wedge product  of $\varphi \colon N' \to N$.
We have a morphism 
$$\varphi_* \colon C_{p,q}^{\Trop, \BM}(\Lambda' ; R) \to C_{p,q}^{\Trop, \BM}(\lvert \Lambda \rvert ; R)$$
defined by 
  $v[P'] \mapsto \varphi_*(v)[\varphi(P')]$
   when $\dim \varphi (P') = \dim P'$
  and 
  $v [P'] \mapsto 0$ when $\dim \varphi (P') \leq \dim P' -1 $
  ($v \in F_p(P', \lvert \Lambda' \rvert ; R ) $).
  This morphism induces 
$$\varphi_* \colon C_{p,q}^{\Trop, \BM}(\lvert \Lambda' \rvert  ; R) \to C_{p,q}^{\Trop, \BM}(\lvert \Lambda \rvert ; R).$$
\end{rem}

\begin{rem}\label{push of wtTrop of alg var:label}
We use notation in \Cref{push tropical chain:label}.
For an irreducible complex algebraic subvariety $Y \subset \Spec \C[M']$,
we have 
$$ \varphi_* (\wtTrop(Y))
    = [K(Y):K(\varphi(Y))] \cdot \wtTrop (\overline{\varphi(Y)})
$$
when $K(Y)$ is algebraic over $K(\varphi (Y))$,
and $\varphi_* (\wtTrop(Y))=0$ otherwise, 
where $K(Y)$ and $K( \varphi (Y) )$ are function fields, 
  and  $\overline{\varphi(Y)}$ is the closure in $\G_m^n = \Spec \C [M]$.
This is the Sturmfels-Tevelev multiplicity formula  (\cite{ST08},  \cite{Gub13}, \cite{BPR16}).
\end{rem}

A complex algebraic variety 
has a natural orientation, and hence gives a semi-algebraic cycle.
We will generalize weighted tropicalizations to semi-algebraic chains in general position.

\section{Semi-algebraic geometry}\label{sec:o_minimal_geometry}

In this section, we recall semi-algebraic geometry, 
which is an o-minimal structure. 
  See \cite{BCR98} and \cite{vdD98} for semi-algebraic (and o-minimal) geometry.
In Section \ref{section admissible and logarithmic integrals},
  we will recall 
allowable and admissible semi-algebraic subsets,
 introduced by Hanamura-Kimura-Terasoma 
 (\cite{HKT15}, \cite{HKT25}). 
 They provide a formulation of semi-algebraic subsets ``in general position'' used in this paper.

A \emph{semi-algebraic} subset in $\R^n$
 is a finite union of subsets of the form 
 $$\{ x=(x_1,\dots,x_n) \in \R^n \mid f_i(x) \geq 0 , g_j (x) >0\}$$
 for finitely many polynomial functions $f_i$ and $g_j$.
Semi-algebraic subsets form an o-minimal structure, and satisfy many nice properties.
A map $f \colon A \to \R^m$ from a semi-algebraic subset $A \subset \R^n$ 
is called a \emph{semi-algebraic} map 
if its graph in $\R^n \times \R^m$ is a semi-algebraic subset. 
For example, 
polynomial functions on $\R^n$ are semi-algebraic, 
and 
$ f(x)= \sqrt{x} \colon \R_{>0} \to \R$ is semi-algebraic.

\begin{exam}\label{complex projective space semi-algebraic:label}
The complex projective space $\P^n(\C)$ can be embedded into 
a Euclidean space $\R^m$ as an algebraic subset (e.g., \cite[Section 2]{Tai68}).
In particular, 
every quasi-projective complex algebraic variety $X$
is a semi-algebraic subset of some $\R^m$.
In this way, 
 we can consider semi-algebraic subsets of $X$.
We can also define semi-algebraic subsets for general real algebraic varieties (see e.g., \cite[Chapter 3]{BCR98}).
\end{exam}

\begin{thm}[{\cite[Theorem 8.2.9]{vdD98}}]\label{definable triangulation:label}
  For a semi-algebraic set $S \subset \R^n$,
  there exists a semi-algebraic triangulation of $S$, 
  i.e., 
  a semi-algebraic homeomorphism $\Phi \colon A \cong S $
  from a semi-algebraic subset $A \subset \R^m$
  such that $S $ is the  disjoint union of  
  finitely many semi-algebraic subsets $K_i$ ($i \in I$) 
  whose inverse images $\Phi^{-1}(K_i)$
  are of the form
   $\{ \sum_{j=1}^s t_j a_j \mid t_j >0, \sum_j t_j =1 \} $,
   where  $ a_1, \dots, a_s \in \R^m$ are affinely independent, 
   and for every $K_l $ intersecting with the closure $\overline{K_i}$, 
   the semi-algebraic subset $\Phi^{-1}(K_l)$
   is the relative interior of a face of $\overline{\Phi^{-1}(K_i)}$.

   Moreover, 
   for finitely many semi-algebraic subsets $S_k\subset S$,
    we can take a semi-algebraic triangulation  compatible with $S_k$,
  i.e., each $S_k$ is the union of  some $K_i$.
\end{thm}

The dimension of each $K_i$ in \Cref{definable triangulation:label} is defined as $(s-1)$.
 The dimension of a semi-algebraic set $S$ is the maximum of $\dim K_i$ 
 for a semi-algebraic triangulation.
 This dimension equals the dimension of its Zariski closure, the maximal length of chains of prime ideals containing the defining ideal (see \cite[Section 2.8]{BCR98}).
We also define the dimension of the empty set as $- \infty$.

\begin{thm}[{\cite[Theorem 7.4.2]{vdD98}}]\label{good direction definable :label}
  For a semi-algebraic set $S \subset \R^n$ of dimension $r$,
  there exists an $\R$-linear map $\R^n \to \R^r$ whose restriction to $S$ is finite-to-one onto its image.
\end{thm}

\begin{thm}[{\cite[Theorem 9.1.2]{vdD98}}]\label{trivialization definable subset:label}
  For semi-algebraic sets $S \subset \R^n $ and $A \subset \R^m$ 
  and a continuous semi-algebraic map $f \colon S \to A$,
  there exists a finite partition $A= \bigsqcup_i A_i$ into semi-algebraic sets $A_i$ 
  such that for any $i$, the restriction of $f$ to $f^{-1}(A_i) $  is trivial, i.e., there exists a semi-algebraic set $T_i$ and a semi-algebraic map $g_i \colon f^{-1}(A_i) \to T_i$ such that 
  $(f,g_i) \colon f^{-1}(A_i) \to A_i \times T_i$ is a homeomorphism.
\end{thm}

\begin{cor}\label{injective projection:label}
  Let $S \subset \R^n$ be a closed semi-algebraic set  of dimension $r$, 
  and 
   $f \colon \R^n \to \R^r$ an $\R$-linear map 
   whose restriction to $S$ is finite-to-one onto its image.
  Then there exist
   finitely many closed semi-algebraic subsets $S_l \subset S$ 
   such that 
   $S = \bigcup_{l} S_l$, 
   and the
   restriction of $f$ to $S_l$ is injective for any $l$.
\end{cor}
\begin{proof}
This easily follows from
\Cref{definable triangulation:label}
and 
\Cref{trivialization definable subset:label}
 as follows.
We get 
a finite partition $A = \bigsqcup_{i \in I} A_i$ of $A :=f(S)$,
semi-algebraic sets $T_i$, 
and semi-algebraic maps $g_i \colon S \cap f^{-1}(A_i) \to T_i$
 as in \Cref{trivialization definable subset:label} 
(in this case, each $T_i$ is a finite set).
Then by 
\Cref{definable triangulation:label},
we get a triangulation $K = (K_j)_j$ of $S$ compatible with $(f,g_i)^{-1}(A_i \times \{ p_i \}) $ ($i \in I$, $ p_i \in T_i$).
Then since each $K_j$ is contained in some  $(f,g_i)^{-1}(A_i \times \{ p_i \}) $, 
the restriction of 
$f$ to $K_j$ is injective. 
Each $K_j$ is not necessarily closed, and hence we can not use these as $S_l$ in the assertion.
Unfortunately, 
the restriction of $f$ to the closure $\overline{K_j}$
is not necessarily injective.
We need to take a subdivision as follows.
Let $K_{j,1} , K_{j,2} \subset \overline{K_j}$ be different faces such that $f(K_{j,1}) \cap  f(K_{j,2}) \neq \emptyset$.
Then
we have 
   $K_{j,k} \subset (f,g_i)^{-1}(A_i \times \{ p_{k,i} \}) $  ($ k=1,2$) for some $i \in I$ and $ p_{k,i} \in T_i$.
   By \Cref{trivialization definable subset:label},
   one can see that 
$\overline{K_{j,i_1}} \cap K_{j,i_2} = \emptyset $ for $\{ i_1,i_2 \}= \{ 1,2 \}$.
Hence the restriction of $f$ is injective on  $S_l:= \overline{K'_l}$
for the barycentric subdivision $K' =(K'_l)_l$ of $K$.
These $S_l$ are the required closed semi-algebraic subsets.
\end{proof}

We shall use the following lemma in Subsection \ref{Local case:local}.

\begin{lem}\label{certain subdivision of semi-algebraic subsets:label}
Let $S \subset \R^n$ be a locally closed semi-algebraic subset, 
and $T \subset S$ and $U \subset \overline{S} \setminus S$ semi-algebraic subsets
such that $\dim (\overline{T} \cap U) \leq \dim U -1$,
and $\overline{U} \cap S = \emptyset$, 
where overlines are closures in $\R^n$.
Then 
there exist semi-algebraic subsets $S_1, S_2 \subset S$ closed in $S$
such that 
\begin{itemize}
  \item  $S = S_1 \cup S_2$,
  \item  $S_1 \cap T  = \emptyset$,
  \item  $ \dim (\overline{S_2} \cap U) \leq \dim U -1$.
\end{itemize}
\end{lem}
\begin{proof}
  By \Cref{definable triangulation:label} and barycentric subdivisions, 
  we may assume that 
  $S$ and $\overline{S}$ are open subsets of the standard simplex $\Delta^m$ 
  of the form $\Delta^m \setminus \bigcup \relint \sigma$, 
  where $\sigma$ are some faces of $\Delta^m$,
  and $T \subset S$  and $U \subset \overline{S} \setminus S$
  are the closures (in $S$ and $\overline{S}$) of the relative interiors of faces $\sigma_T$ and $\sigma_U$ of $\Delta^m$.
  Then $\dim (\overline{T} \cap U) \leq \dim U -1$ 
  means that 
  $\overline{T} \cap U$ is the closure of the relative interior of a proper face $\sigma_{T,U} \subsetneq \sigma_U$.
  There are closed semi-algebraic subsets 
     $\Delta_1, \Delta_2 \subset \Delta^m$
     such that 
     \begin{itemize}
       \item $\Delta = \Delta_1 \cup  \Delta_2$, 
       \item $\Delta_1 \cap \sigma_T = \sigma_{T,U} $, 
       \item $\Delta_2 \cap \sigma_U = \sigma_{T,U}$ 
     \end{itemize}
    (e.g., $\Delta_1$ and $\Delta_2$ are given by a hyperplane $H$ containing $\sigma_{T,U}$ which divides $\Delta^m$ into two areas containing $\sigma_U \setminus \sigma_{T,U}$ and $\sigma_T \setminus \sigma_{T,U}$).
  Then $S_1 := S \cap \Delta_1$ and $S_2 := S \cap \Delta_2$
  are the required semi-algebraic subsets.
   Obviously, $S=S_1 \cup S_2$.
  We have 
    $$ S_1 \cap T \subset S \cap \Delta_1 \cap \sigma_T
                  = S \cap \sigma_{T,U}
                  \subset S \cap \sigma_U = \emptyset .$$  
   The last equality is because $\sigma_U \cap \overline{S} = \overline{U}$ and 
     $\overline{U} \cap S = \emptyset$.
  We also have 
   $$ \overline{S_2} \cap U \subset \overline{S} \cap \Delta_2 \cap \sigma_U  
          \subset \sigma_{T,U} \subsetneq \sigma_U.$$
          Hence $\dim (\overline{S_2} \cap U) \leq \dim U -1 $.
\end{proof}

 Let $Y \subset \R^n$ be a locally closed semi-algebraic subset, 
 e.g., a quasi-projective complex algebraic subvariety (\Cref{complex projective space semi-algebraic:label}).
 For a semi-algebraic triangulation $ K=  \{K_i\}_i$ of $Y$, 
 we put $C_*^{\semialg, \BM}(K;\Q)$ the chain complex with $\Q$-coefficients generated by
  $\{[\overline{K_i}]  \}_i $, 
 where closures $\overline{K_i}$ are taken in $Y$. 
 (Note that $\overline{K_i}$ is not necessarily compact, and $\BM$ stands for ``Borel-Moore''.)
 A subdivision $K'$ of $K$, i.e., a semi-algebraic triangulation compatible with $\{ K_i \}_i$,  induces a natural morphism 
 $C_*^{\semialg, \BM}(K;\Q)  \to C_*^{\semialg, \BM}(K';\Q)$.
 We put $C_*^{\semialg, \BM}(Y;\Q)$ the direct limit of
 $C_*^{\semialg, \BM}(K;\Q)$, where $K$ runs through all semi-algebraic triangulations of $Y$.
 The homology groups of $C_*^{\semialg, \BM}(Y;\Q)$
 are isomorphic to Borel-Moore (i.e., locally finite) homology groups of $Y $.
 Note that by \Cref{definable triangulation:label}, 
 any closed semi-algebraic subset $S \subset Y$ of pure dimension $r$ with a fixed orientation
 gives a class $[S] \in C_r^{\semialg, \BM}(Y;\Q)$.

 Let 
 $\gamma = \sum_{K_i \in K} a_{K_i} [\overline{K_i}] \in C_*^{\semialg, \BM}(K;\Q)$ ($a_{K_i} \in \Q$) 
 be a chain.
 By abuse of notation, 
 let $\gamma$ also denote its class in $C_*^{\semialg, \BM}(Y;\Q)$. 
 We put $\supp \gamma := 
 \bigcup_{\substack{ 
      K_i \in K, \\ a_{K_i} \neq 0
      }
      } \overline{K_i}$
  the \emph{support} of $\gamma$.

 We shall fix notation of two elementary operations, 
 which will be used to define weighted tropicalizations.
 Let $Z \subset Y$ be a locally closed semi-algebraic subset,
  and $K=  \{K_i\}_i$ a semi-algebraic triangulation of $Y$
    compatible with $Z$.
  We put 
    $K \cap Z :=  \{K_i\}_{ K_i \subset Z}$ 
    its restriction to $Z$.

    \begin{dfn}\label{intersection of chains:label}
  For a chain
   $$ \gamma = \sum_{K_i} a_{K_i} [\overline{K_i}]  \in C_*^{\semialg, \BM}(K;\Q) $$
   ($a_{K_i} \in \Q$),
  we put 
  $$\gamma \cap_{\set} Z := \sum_{K_i \subset Z} a_{K_i} [\overline{K_i}^{Z}]
   \in C_*^{\semialg, \BM}(K \cap Z ;\Q), $$
  where $\overline{K_i}^{Z}$
   is the closure in $Z$. 
    \end{dfn}

   By \Cref{definable triangulation:label},
   this induces a  map 
   $$-\cap_{\set} Z \colon C_r^{\semialg, \BM}(Y;\Q) \to C_r^{\semialg, \BM}(Z;\Q) $$
   for each $r$.
   Note that $-\cap_{\set} Z$ is not compatible with the boundary maps in general.
   When $Z$ is closed in $Y$, 
   by the natural embedding 
   $C_r^{\semialg, \BM}(Z;\Q) \hookrightarrow C_r^{\semialg, \BM}(Y;\Q)$, 
   we also consider
    $\gamma \cap_{\set }Z \in C_r^{\semialg, \BM}(Y;\Q)$.

  \begin{dfn}\label{closures of chains:label}
  For 
  a chain 
  $$\beta = \sum_{ K_i \subset Z} b_{K_i} [\overline{K_i}^Z]  \in C_*^{\semialg, \BM}(K \cap Z;\Q)
    $$
  ($b_{K_i} \in \Q$), 
  we put 
  $$\overline{\beta}^Y := \sum_{K_i \subset Z} b_{K_i} [\overline{K_i}^Y]
   \in C_*^{\semialg, \BM}(K  ;\Q), $$
   where for clarity, we put $\overline{K_i}^Y$
   the closure in $Y$.
    \end{dfn}

   By \Cref{definable triangulation:label},
   this induces a map
   $$\overline{ \cdot }^Y \colon C_r^{\semialg, \BM}(Z;\Q) \to C_r^{\semialg, \BM}(Y;\Q) $$
   for each $r \in \Z_{\geq 0}$.
   Note that $\overline{ \cdot }^Y$ is not compatible with the boundary maps in general.

 \begin{rem}\label{semialgebraic push:label}
Let $Y' \subset \R^m$ be a locally closed semi-algebraic subset, 
and 
$\varphi \colon Y' \to Y$ a continuous semi-algebraic map.
We define a map 
$$ \varphi_*  \colon C_r^{\semialg, \BM}(Y';\Q) \to C_r^{\semialg, \BM}(Y;\Q) $$
as follows.
Let $ K' = (K'_i)_i$ be  a semi-algebraic triangulation (\Cref{definable triangulation:label}) of $Y'$.
For each $r$-dimensional semi-algebraic set $K'_i$, 
we take a trivialization (\Cref{trivialization definable subset:label}) $K'_i=\bigsqcup_l K'_{i,l}$ of $\varphi |_{K'_i}$ with connected fibers.
Then we put 
$\varphi_*([\overline{K_i'}^{Y'}]) $ 
the sum of 
$ [\overline{\varphi(K_{i,l}')}^{Y}]$ 
over all $l$ with 
$\dim \varphi (K_{i,l}') = r$.
The map $\varphi_*$ is compatible with boundary maps when $\varphi$ is proper.
  \end{rem}

\section{Admissible semi-algebraic chains}\label{section admissible and logarithmic integrals}
In this section, 
we recall 
\emph{admissible} semi-algebraic chains 
in the sense of 
 Hanamura-Kimura-Terasoma 
 (\cite{HKT15} and \cite{HKT25}). 
In Section \ref{subsection overview of semi-algebraic construction}, we will generalize \emph{weighted tropicalizations} of 
  complex algebraic varieties to admissible semi-algebraic chains. 
Weights will be defined by certain logarithmic integrals.
The absolute convergence of the logarithmic integrals
will be proven by  
using \emph{allowable} semi-algebraic subsets 
introduced by 
 Hanamura-Kimura-Terasoma 
 (\cite{HKT15}).

\subsection{Allowable semi-algebraic subsets}
In this subsection, we shall recall \emph{allowable} semi-algebraic subsets, introduced by Hanamura-Kimura-Terasoma
 \cite[Section 3]{HKT15}, and logarithmic integrals on them.

Let $r_1,\dots,r_p$ be the natural coordinates of $\R^p$.
 Let $H_i:= \{ r_i =0 \}$ be a hyperplane ($ 1 \leq i \leq p$)
 in $\R^p \times \R^{n-p} $  or $\R^p \times (S^1)^{n-p}$.
 (Originally, Hanamura-Kimura-Terasoma 
 (\cite{HKT15}, \cite{HKT25}) considered only the case of 
  $\R^p \times \R^{n-p} $.)

 \begin{dfn}[{Hanamura-Kimura-Terasoma \cite[Definition 3.1]{HKT15}}]\label{defition allowability :label}
 Let $C$ be a closed semi-algebraic subset of $\R^p \times \R^{n-p}$ or $\R^p \times (S^1)^{n-p}$.
 We say that $C$ is \emph{allowable} 
 if for a non-empty subset $I \subset \{ 1,\dots,p \}$, 
   we have 
   $$\dim \big(C \cap \bigcap_{i \in I} H_i\big)
    \leq \dim  \big(\bigcap_{i \in I}  H_i \big)-1  = n - \# I -1.$$
 \end{dfn}

 \begin{thm}[{Hanamura-Kimura-Terasoma \cite[Theorem 3.12]{HKT15}}]\label{allowable integral absolutely converges:label}
 Let $C$ be a compact allowable semi-algebraic subset of $\R^p \times \R^{n-p}$ or $\R^p \times (S^1)^{n-p}$, 
 and $\omega$ be a differential form of the form 
 $$\omega = d \log r_1 \wedge \dots \wedge d \log r_p  
                    \wedge \eta$$
          for some smooth differential $(n-p)$-form $\eta$.
    Then  the integral 
    $\int_C \omega$
    absolutely converges.
 \end{thm}

 \subsection{Admissible semi-algebraic subsets}
In this subsection, we shall recall \emph{admissible} semi-algebraic chains, introduced by Hanamura-Kimura-Terasoma
 \cite{HKT15}.
 
 Let $M$ be a free $\Z$-module of finite rank, 
 and $N:= \Hom (M,\Z)$.

\begin{dfn}\label{definition of admissible semi-algebraic subsets}
  Let $T_{\Sigma}$ be the smooth quasi-projective toric variety over $\C$ corresponding 
   to a unimodular quasi-projective fan $\Sigma$ in $N_\R$.
  A compact semi-algebraic set $S \subset T_{\Sigma}(\C)$ of pure dimension $r$
  is said to be \emph{admissible}
  if 
  we have 
  $$\dim(S  \cap   O(\sigma)(\C)) \leq r -2 \dim \sigma $$ 
  for $\sigma \in \Sigma$.
  A semi-algebraic chain
  $\gamma$ in $T_{\Sigma} (\C)$
  is said to be \emph{admissible}
  if its support is admissible.
\end{dfn}

\begin{rem}\label{blow-up of admissible is also admissible}
Let $T_{\Sigma'} \to T_{\Sigma}$ be a toric blow-up with smooth $T_{\Sigma'}$.
  When $S\subset T_{\Sigma} (\C)$ is admissible,
  the closure $\overline{S \cap \G_m^n(\C)} $ in $T_{\Sigma'} (\C)$ is also admissible.
  This is because 
    $\overline{S \cap \G_m^n(\C)}  $ is contained in the inverse image of $S$. 
\end{rem}

\begin{dfn}\label{definition of admissible semi-algebraic subsets in Cn}
  Let $S \subset \G_m^n (\C)$ be a closed semi-algebraic set  of pure dimension $r$.
  Then $S$
  is said to be \emph{admissible}
  if its closure $\overline{S}$ in some smooth quasi-projective toric variety $T_{\Sigma} (\C)$ is admissible (in particular, compact).
  A semi-algebraic chain
  $\gamma$ in $\G_m^n (\C)$
  is said to be \emph{admissible}
  if its support is admissible.
\end{dfn}

\begin{exam}\label{algebrac varieties are admissble:label}
\begin{itemize}
    \item 
By \Cref{the existence trop compactn:label} and \Cref{remark on trop cpt Schon:label}, 
every complex algebraic subvariety $Y \subset \G_m^n$ 
is admissible. 
For example, when 
$$ Y := \{ (x,y) \mid x+y+1 =0 \} \subset (\C^{\times})^2$$
is the projective line minus $3$ points, 
the closure $\overline{Y} (\C)$ of $ Y (\C)$ in $\P^2(\C)$ is admissible 
(i.e., $ \overline{Y} (\C) (\cong \P^1 (\C) ) $
    does not intersect with $0$-dimensional torus orbits of $\P^2(\C)$). 
\item By definition, every compact semi-algebraic subset 
       $S \subset \G_m^n(\C)$ of pure dimension
       (e.g., $(S^1)^n \subset \G_m^n (\C)$)
       is admissible.
\item The direct product $S_1 \times S_2 \subset \G_m^{n_1}(\C) \times \G_m^{n_2}(\C)$ of admissible semi-algebraic subsets 
       $S_i \subset \G_m^{n_i}(\C)$ ($i =1,2$)
       is admissible. 
       When the closure of $S_i$ in $T_{\Sigma_i}(\C)$
        ($i =1,2$)
       is admissible, 
       the closure of $S_1 \times S_2 $ in $T_{\Sigma_1\times \Sigma_2}(\C)$
       is admissible, 
       where we put 
       $$ \Sigma_1 \times \Sigma_2 := \{ \sigma_1 \times \sigma_2 \}_{\sigma_i \in \Sigma_i  (i=1,2)} .$$
\end{itemize}
\end{exam}

\begin{rem}\label{admissible compactifications:label}
When $S \subset T_{\Sigma} (\C)$ is admissible, 
for a cone $\sigma \in \Sigma$, 
we have 
  $$\dim(\overline{S \cap (\C^{\times})^n }  \cap   (O(\sigma)(\R_{>0}) \times (S^1)^n ) ) \leq r - \dim \sigma  ,$$
  where $\overline{S \cap (\C^{\times})^n }$ is the closure in 
    $T_{\Sigma} (\R_{>0}) \times (S^1)^n$.
This  is because $\overline{S \cap (\C^{\times})^n }$ is contained in the inverse image of $S$
under the map in \Cref{projection R>0 to C:label}.
\end{rem}

 Let  $V \subset (\C^{\times})^n$ be an admissible closed semi-algebraic subset of dimension $d $
  such that the closure $\overline{V}^{\C}$ in $T_{\R_{\geq 0}^n } (\C)$
      is admissible,
      where $T_{\R_{\geq 0}^n }(\C)$ is a smooth affine toric variety 
      corresponding to a cone $\R_{\geq 0}^n$.
 Let $ 0 \leq q \leq n$ and $ 0 \leq s \leq d-2q$ be integers such that  $d-q \leq n$.
 We put 
  \begin{align*}
   \varphi  \colon  
     T_{ \R_{\geq 0}^n }(\R_{>0}) \times (S^1)^n 
     \cong \R_{\geq 0}^{n} \times (S^1)^n
    \to &
           \R_{\geq 0}^s \times (S^1)^{d-2q-s }  \times (S^1)^q     \\
          ((r_i)_{i=1}^{n}, (e^{i \theta_k})_{k=1}^n) 
          \mapsto &
          ((r_i)_{i=1}^s , (e^{i \theta_k} )_{ k=s+1}^{ d-2q}, (e^{i \theta_k} )_{ k=n-q+1}^{ n}
          )
  \end{align*}
a projection.

\begin{lem}\label{allowability of some set:label}
 The  semi-algebraic subset 
$$ \varphi (
     \overline{V} \cap 
     (\R_{\geq 0}^{n-q} \times \{ 0 \}^q \times (S^1)^n)
     ) 
     \subset \R^s \times (S^1)^{d-2q-s }  \times (S^1)^q
     $$
is allowable,
 where
 $\overline{V}$ is the closure in 
    $T_{\R_{\geq 0}^n}(\R_{>0}) \times (S^1)^n $,
    and 
 $\R^s$ plays the role of $\R^p$ in \Cref{defition allowability :label}.
\end{lem}
\begin{proof}
Since $\overline{V}^{\C} \subset T_{\R_{\geq 0}^n} (\C)$ is admissible (in particular, compact), 
 and $\overline{V}$ is contained in the inverse image of $\overline{V}^{\C}$
under the proper map in \Cref{projection R>0 to C:label}, 
the closure $\overline{V}$ is compact. So is 
$\varphi (
     \overline{V} \cap 
     (\R_{\geq 0}^{n-q} \times \{ 0 \}^q \times (S^1)^n)
     )$.
For a non-empty subset $I \subset \{ 1,\dots, s \}$, 
 we have 
\begin{align*}
 & \varphi (
     \overline{V} \cap 
     (\R_{\geq 0}^{n-q} \times \{ 0 \}^q \times (S^1)^n)
     ) 
     \cap 
     (\{0\}^I \times 
     \R_{\geq 0}^{ \{1,\dots,s\} \setminus I } 
     \times (S^1)^{d-2q-s }  \times (S^1)^q 
     ) \\
  =&  \varphi (
     \overline{V} \cap 
     ( \{0\}^I \times
      \R_{\geq 0}^{ \{1,\dots,n-q\} \setminus I }
        \times \{ 0 \}^q \times (S^1)^n)
     ).
\end{align*}
We consider a partial compactification
$$ (\C^{\times})^I \times 
    \R_{> 0}^{ \{1, \dots, n\} \setminus I }
    \times (S^1)^{ \{1, \dots, n\} \setminus I } 
   \subset
    \C^I \times 
    \R_{\geq 0}^{ \{1, \dots, n\} \setminus I }
    \times (S^1)^{ \{1, \dots, n\} \setminus I } 
    .$$
We put $\overline{V}^{\C^I}$ the closure in the right-hand side.
Because of the properness of a projection
\begin{align*}
    \psi \colon & \{0\}^I \times
      \R_{\geq 0}^{ \{1,\dots,n-q\} \setminus I }
        \times \{ 0 \}^q \times (S^1)^n  \\
        \twoheadrightarrow &
         \{0\}^I \times
      \R_{\geq 0}^{ \{1,\dots,n-q\} \setminus I }
        \times \{ 0 \}^q \times (S^1)^{\{ 1,\dots,n \} \setminus I}
          \subset
    \C^I \times 
    \R_{\geq 0}^{ \{1, \dots, n\} \setminus I }
    \times (S^1)^{ \{1, \dots, n\} \setminus I } ,
\end{align*}
we have 
\begin{align*}
    & \varphi (
     \overline{V} \cap 
     ( \{0\}^I \times
      \R_{\geq 0}^{ \{1,\dots,n-q\} \setminus I }
        \times \{ 0 \}^q \times (S^1)^n)
     ) \\
  = &  \varphi' (\psi (
     \overline{V} \cap 
     ( \{0\}^I \times
      \R_{\geq 0}^{ \{1,\dots,n-q\} \setminus I }
        \times \{ 0 \}^q \times (S^1)^n)
     )  ) \\
  = & \varphi' (
     \overline{V}^{\C^I} \cap 
     ( \{0\}^I \times
      \R_{\geq 0}^{ \{1,\dots,n-q\} \setminus I }
        \times \{ 0 \}^q \times (S^1)^{ \{1,\dots,n\} \setminus I }
        )
     ),
\end{align*}
where $\varphi'$ is the projection 
  $$ \C^I \times 
    \R_{\geq 0}^{ \{1, \dots, n\} \setminus I }
    \times (S^1)^{ \{1, \dots, n\} \setminus I } 
    \to \R_{\geq 0}^s \times (S^1)^{d-2q-s }  \times (S^1)^q.$$
By the admissibility of $\overline{V}^{\C}$ and 
\Cref{admissible compactifications:label}, 
we have 
$$ \dim (
  \overline{V}^{\C^I} \cap 
     ( \{0\}^I \times
      \R_{\geq 0}^{ \{1,\dots,n-q\} \setminus I }
        \times \{ 0 \}^q \times (S^1)^{ \{1,\dots,n\} \setminus I }
        )
) \leq d - q - 2\#I.
$$
Hence 
$\varphi (
     \overline{V} \cap 
     (\R_{\geq 0}^{n-q} \times \{ 0 \}^q \times (S^1)^n)
     )$   
     is allowable.
\end{proof}

\section{Weighted tropicalizations of semi-algebraic chains}\label{subsection overview of semi-algebraic construction}

In this section, 
we shall introduce the
\emph{weighted tropicalization} 
 $$\wtTrop(\gamma)  \in \bigoplus_{p+q=d} C_{p,q}^{\Trop, \BM} (\R^n;\C)$$
 (below \Cref{indep of wt Trop:label})
for an admissible semi-algebraic chain
$\gamma \in C_d^{\semialg, \BM}(\G_m^n(\C); \Q )$.
Let $\Sigma$ be a unimodular fan such that the closure of 
$\supp (\gamma)$ in $T_{\Sigma} (\C)$ is admissible.

Let $\sigma \in \Sigma$ be a cone of dimension $q \geq 1$,
and $l_1,\dots, l_q \in \Sigma$ the $1$-dimensional cones generating $\sigma$.
Let
  $$ \overline{\gamma}^{T_{l_1}(\R_{>0}) \times (S^1)^n}  \in C_d^{\semialg, \BM}( T_{l_1}(\R_{>0}) \times (S^1)^n;\Q)$$
   be the closure (\Cref{closures of chains:label}).
We put 
$$ \partial_{l_1} \gamma 
    := (\partial \overline{\gamma}^{T_{l_1}(\R_{>0}) \times (S^1)^n}) 
     \cap_{\set} (O(l_1) (\R_{>0}) \times (S^1)^n) 
    \in  C_{d-1}^{\semialg, \BM}( O(l_1)(\R_{>0}) \times (S^1)^n;\Q)
  $$
  (\Cref{intersection of chains:label}),
where $\partial $ is the usual boundary.
We also put 
$$ \partial_\sigma \gamma 
  :=  \partial_{l_q} \dots \partial_{l_2}
 \partial_{l_1} \gamma 
    \in  C_{d-q}^{\semialg, \BM}( O(\sigma)(\R_{>0}) \times (S^1)^n;\Q)
    ,$$
  where by abuse of notation, let 
  $l_i$ ($2 \leq i \leq q$)
  also denote 
  its image under the projection 
     $N_\R  \twoheadrightarrow N_{\R_{\geq 0} \langle l_1,\dots, l_{i-1} \rangle , \R }$.
  We also put $\partial_{\{0\}} \gamma := \gamma$.

\begin{rem}
In general,
the semi-algebraic chain $\partial_{\sigma} \gamma$
depends on the choice of the order of $l_1,\dots,l_q$.
However, 
 we will show that 
for sufficiently fine $\Sigma$, 
the chain
   $\partial_{\sigma} \gamma$ does not depend on the choice of the order 
 (up to suitable signs) (\Cref{indep of wt Trop:label}).
\end{rem}

\begin{exam}\label{exam wt Trop:label}
Let 
$$ V (\C) := \{ (x,y) \mid x+y+1 =0 \} \subset (\C^{\times})^2$$
be the projective line minus $3$ points, 
and $\Sigma$ be the unimodular fan corresponding to a toric variety $\P^2  $.
Then the closure $\overline{V}^{\C} (\C)$ of $ V (\C)$ in $\P^2 (\C)$ is admissible, 
(i.e.,  $\overline{V}^{\C} (\C) (\cong \P^1 (\C))$ does not intersect with $0$-dimensional torus orbits of $\P^2(\C)$).
In this case, 
the closure $\overline{V}$ of $V(\C)$ in $T_{\Sigma} (\R_{>0}) \times (S^1)^2$
is homeomorphic to a pair of pants.
It is given by replacing $3$ points in $\P^1(\C) \cong \overline{V}^{\C} (\C)$ by circles $S^1$.

Each circle can be seen more explicitly as follows.
Let $l \in \Sigma$ be the $1$-dimensional cone corresponding to 
a line $ \{x =0\} \subset \P^2$.
Then we have 
$$ T_{l} (\R_{>0}) \times (S^1)^2 \cong \R_{\geq 0} \times S^1 \times \C^{\times},$$
where  $\R_{\geq 0} \times S^1 $ is the ``$x$-component'', and 
 $\C^{\times}$ is the $y$-component. 
By this identification, 
we have 
$$ \overline{V} \cap (O(l)(\R_{>0}) \times (S^1)^2)
   \cong \{ 0 \} \times S^1 \times \{ -1  \}.$$
Hence $\partial_l [V] = - [S^1 \times \{-1\}]$.
\end{exam}

We take an isomorphism 
  $T_{\sigma} \cong  \G_m^{n-q} \times  \A^q$.
  This isomorphism induces a homeomorphism
  \begin{align*}
    O(\sigma)(\R_{>0}) \times (S^1)^n
      \cong  &
          (\C^{\times})^{n-q} \times (S^1)^q .
  \end{align*}
  We put $z_1,\dots,z_{n-q}$ and $w_{n-q+1},\dots,w_n$ the coordinates of 
  $  \G_m^{n-q} \times  \A^q$. 
  We put $z_i=r_i e^{i \theta_i}$ and $w_j = r_j e^{i \theta_j}$ the polar coordinates.
  We consider $z_1,\dots,z_{n-q}$ and $e^{i \theta_{n-q+1}},\dots, e^{i \theta_n}$ 
   as the coordinates of 
   $(\C^{\times})^{n-q} \times (S^1)^q.$
In the following,
   we shall use multi-index notation, 
   e.g., $$ d  (- i \log z_{ \{1,\dots, s \} } )
        := d (-i \log z_{1})
         \wedge \dots \wedge d (-i \log  z_s ) .$$

\begin{dfn}
For $I \subset \{ 1,\dots, n-q \}$ 
   and $J \subset \{ n-q+1, \dots, n  \}$ 
   with $\# (I \cup J) =d-q$,
 we put 
  \begin{align*}
     \wtTrop (\gamma)_\sigma 
   (z_{I}\wedge w_{J} ) 
 := 
   \bigg(\frac{1}{2 \pi i} \bigg)^{d-q}
  \int_{  \partial_{\sigma} \gamma } 
   d (  - \log z_{I}) \wedge 
  d (- i \theta_{J})  .
  \end{align*}
\end{dfn}

\begin{exam}
In the setting of \Cref{exam wt Trop:label}, 
we have 
$$ \wtTrop ([V])_l (x) =  
   \frac{1}{2 \pi i} 
   \int_{ - [S^1] }  d (- i \theta_x) = 1, $$
   where we put $x = \lvert x \rvert e^{i \theta_x} $.
\end{exam}

\begin{rem}
  Since $ \supp (\partial_{\sigma} \gamma ) 
  \subset \overline{\supp (\gamma) }$ and $\supp (\gamma) $ is admissible, 
   the projection of  
    $ \supp (\partial_{\sigma} \gamma ) \subset (\C^{\times})^{n-q} \times (S^1)^q $
    to  $ (\C^{\times})^{n-q}$ 
    is of dimension $\leq d-2q$.
 Hence for $J $ with $\# J \leq q-1$, 
  we have 
 $$ 
     \wtTrop (\gamma)_\sigma 
   ( z_{I} \wedge w_{J}) = 0.$$
More precisely,
  for $K \subset I$ and $J $ with $\# J \leq q-1$, 
 we have 
  \begin{align}\label{integral = 0equation}
  \int_{   \partial_{\sigma} \gamma } 
   d \log r_{K}  \wedge 
  d i \theta_{ I \setminus K }
  \wedge  
  d i \theta_{J}
  =0. 
  \end{align}
\end{rem}

\begin{lem}\label{absolutely converges:label} 
For $I= \{ i_1,\dots, i_{d-2q} \} \subset \{ 1,\dots, n-q \}$,  
the integral 
  \begin{align*}
  \int_{  \partial_{\sigma} \gamma } 
   d \log z_{I } \wedge 
  d \theta_{ \{ n-q+1,\dots,n \} }
  \end{align*}
  absolutely converges.
\end{lem}

\begin{rem}\label{choice of basis:label}
  Recall that 
  a different choice 
  of the isomorphism 
  $T_{\sigma} \cong  \G_m^{n-q} \times  \A^q$
  is given by 
  $$w_{n-q+1}' := w_{n-q+1} \prod_{i=1}^{n-q}z_i^{a_{n-q+1,i}}, 
  \dots, 
  w_{n}' : = w_{n} \prod_{i=1}^{n-q}z_i^{a_{n,i}} 
  $$
  ($a_{j,i} \in \Z$),
  a permutation of $w_{n-q+1}', \dots, w_n'$, 
  and an element of $\GL_{n-q} (\Z)$ (acting on $\G_m^{n-q} $).
In particular, 
by (\ref{integral = 0equation}),
the absolute convergence of 
  \begin{align*}
  \int_{  \partial_{\sigma} \gamma } 
   d \log z_{I } \wedge 
  d \theta_{ \{ n-q+1,\dots,n \} }
  \end{align*}
  for all $I$
 does not depend on the choice of 
  the isomorphism 
  $T_{\sigma} \cong  \G_m^{n-q} \times  \A^q$.
\end{rem}

\begin{proof}
By taking a subdivision of $\gamma$, 
we may assume  that 
there exists an $n$-dimensional unimodular cone $\tau $
    such that 
      $\sigma$ is a face of $\tau$, 
    the closure $\overline{\supp (\gamma)}$
    in $T_{\tau} (\R_{>0}) \times (S^1)^n$
    is compact,
    and the closure $\overline{\supp (\gamma)}^{\C} $
    in $T_{\tau} (\C)$ is admissible.
 It suffices to show the absolute convergence of the integral on 
 $$ \overline{\supp (\gamma)}
 \cap 
    (O(\sigma)(\R_{>0}) \times (S^1)^n)  
   .$$
   By \Cref{choice of basis:label},
  we may also assume that 
  the coordinates $z_1,\dots,z_{n-q}, w_{n-q+1},\dots,w_n$ 
    of 
    $T_{\sigma} (\C) \cong  \G_m^{n-q} (\C) \times  \A^q (\C)$ extend to coordinates of $T_\tau (\C) \cong \A^n (\C) = \C^n$.
  Then $d \log z_{I } \wedge 
  d \theta_{ \{ n-q+1,\dots,n \} }$ is the sum of   
  \begin{align*}
   \pm
   d \log r_{J}  \wedge 
  d i \theta_{ I \setminus J }
  \wedge  
  d \theta_{ \{ n-q+1 ,\dots, n \} }
  \end{align*}
  for subsets $J  \subset I$.
    Then the assertion follows from 
  \Cref{allowable integral absolutely converges:label}
  and \Cref{allowability of some set:label}.
\end{proof}

Consequently, 
we get an element
 $$ \wtTrop (\gamma)_\sigma
    \in  
     \bigwedge^{d-2q} \Z^n \otimes \C \wedge  \bigwedge^q
      \Span_\C \sigma  
    \subset  \bigwedge^{d-q} \Z^n \otimes \C = F_{d-q} (0, \R^n ; \C)$$
(which depends on the choice of the order of $l_1,\dots,l_q$ in general).

\begin{lem}
Let $\sigma \in \Sigma$ be a unimodular cone, 
and $\tau \subset \sigma$ a unimodular cone 
  such that 
   $\relint \tau \subset \relint \sigma$
   and $\dim \tau \leq \dim \sigma -1$.
Then we have 
  $\wtTrop(\gamma)_\tau=0$.
\end{lem}
\begin{proof}
  The image of 
  $ \supp (\partial_{\tau} \gamma ) 
     \subset O(\tau)(\C)  \times (S^1)^{\dim \tau} $
     under the projection 
     $$ \Psi \colon O(\tau)(\C)  \times (S^1)^{\dim \tau} \cong 
        O(\sigma)(\C) \times (\C^{\times})^{\dim \sigma - \dim \tau}  \times (S^1)^{\dim \tau} \to 
       O(\sigma)(\C)  
       $$
       is contained in 
       a semi-algebraic subset $\overline{\supp (\gamma)}^{\C} \cap O(\sigma) (\C)$
      of dimension  $\leq (d-2\dim \sigma)$,
     where  $\overline{\supp (\gamma)}^{\C}$ is the closure in $T_{\Sigma} (\C)$.
  Hence 
  there is a dense semi-algebraic subset $C \subset \supp (\partial_{\tau} \gamma ) $ 
  such that 
  the fibers of $\Psi |_{C}$
   are of dimension $(2 \dim \sigma - \dim \tau)$,
    i.e., are maximal dimensional subsets in  
    $(\C^{\times})^{\dim \sigma - \dim \tau}  \times (S^1)^{\dim \tau}$.
  Then 
   since $\wtTrop(\gamma)_\tau$
   is given by integrals of wedge products of holomorphic forms on $O(\tau)(\C)   \cong 
        O(\sigma)(\C) \times (\C^{\times})^{\dim \sigma - \dim \tau} $ and differential forms on 
        $(S^1)^{\dim \tau}$,
   and $\dim \sigma - \dim \tau \geq 1$,
     we have $\wtTrop(\gamma)_\tau = 0$.
\end{proof}

\begin{thm}\label{indep of wt Trop:label}
Let
$\gamma \in C_d^{\semialg, \BM}(\G_m^n(\C); \Q )$
be  an admissible semi-algebraic chain.
Then there exists a unimodular fan $\Sigma$
satisfying the following.
\begin{itemize}
    \item  
The closure of 
$\supp (\gamma)$ in $T_{\Sigma} (\C)$ is admissible. 
\item 
 Let $\sigma \in \Sigma$ 
 be a unimodular cone. 
     Then 
   the weights
  $\wtTrop (\gamma)_{\sigma}$ 
  are independent of the order of $1$-dimensional faces of $\sigma$ up to signs.
  Reversing 
   the induced orientation of $\sigma$ multiplies its weight by $-1$. 
 \item Let $\tau \subset \R^n$ 
 be a unimodular cone
    such that $\relint \tau \subset \relint \sigma$
     and $\dim \tau = \dim \sigma$.
     Then 
   for  orders of $1$-dimensional faces of $\tau$ and $\sigma$ with compatible orientations, 
  we have 
  $$ \wtTrop(\gamma)_{\tau}
      = \wtTrop(\gamma)_{\sigma}. $$
\end{itemize}
\end{thm}

Proof of \Cref{indep of wt Trop:label} will be given in Section \ref{subsec partial phasa tropicalizations}.

\begin{rem}\label{wt Trop fan refinement:label}
 Any unimodular refinement $\Sigma'$ of $\Sigma$ 
 also satisfies the assertion of \Cref{indep of wt Trop:label}.
In particular, 
 for any unimodular refinement $\Sigma'$ of $\Sigma$,
 we have 
$$ \sum_{\sigma' \in \Sigma'} \wtTrop(\gamma)_{\sigma'} \otimes [\sigma']
= 
 \sum_{\sigma \in \Sigma} \wtTrop(\gamma)_\sigma \otimes [\sigma] \in \bigoplus_{p+q=d} C_{p,q}^{\Trop, \BM} (\R^n;\C)$$
\end{rem}

For a fan $\Sigma$ in \Cref{indep of wt Trop:label},
we put 
$$\wtTrop(\gamma ):= \sum_{\sigma \in \Sigma} \wtTrop(\gamma)_\sigma \otimes [\sigma] \in \bigoplus_{p+q=d} C_{p,q}^{\Trop, \BM} (\R^n;\C),$$
the \emph{weighted tropicalization} of $\gamma $.
By \Cref{wt Trop fan refinement:label}, $\wtTrop(\gamma )$
is well-defined, i.e., does not depend on 
the choice of $\Sigma$ or the order of $1$-dimensional faces of cones $\sigma$ ($\sigma \in \Sigma$).

In \Cref{indep of wt Trop:label}, 
the admissibility is required to ensure the absolute convergence of integrals (\Cref{absolutely converges:label}).
Hence $(0,d)$-components of weighted tropicalizations should be 
    well-defined for any semi-algebraic chains of dimension $d$.
    In fact, this is the case.

    For a $0$-chain $\beta$,
    we put $\deg \beta \in \Q$ the sum of its coefficients.

\begin{thm}\label{indep of Trop 0d components:label}
Let $d \leq n$ 
and
$\gamma \in C_d^{\semialg, \BM}(\G_m^n(\C); \Q )$
be  a semi-algebraic chain.
Then there exists a unimodular fan $\Sigma$ of dimension $d$
satisfying the following.
\begin{itemize}
    \item  
The closure of 
$\supp (\gamma)$ in $T_{\Sigma} (\C)$ is compact. 
\item 
 Let $\sigma \in \Sigma$ 
 be a unimodular cone of dimension $d$.
     Then 
  $\deg (\partial_{\sigma} \gamma) $ 
  is independent of the order of $1$-dimensional faces of $\sigma$  up to signs.
  Reversing 
   the induced orientation of $\sigma$ multiplies $\deg (\partial_{\sigma} \gamma) $ by $-1$. 
\item Let $\tau \subset \R^n$
    be  a unimodular cone of dimension $d$
    such that $\relint \tau \subset \relint \sigma$.
   Then for orders of $1$-dimensional faces of $\tau$ and $\sigma$ with compatible orientations, 
  we have 
  $$ \deg (\partial_{\sigma} \gamma) =
  \deg (\partial_{\tau} \gamma) .$$
\end{itemize}
\end{thm}

Proof of \Cref{indep of Trop 0d components:label} will also be given in Section \ref{subsec partial phasa tropicalizations}.

For a fan $\Sigma$ in \Cref{indep of Trop 0d components:label},
we put 
$$\Trop(\gamma ):= \sum_{\sigma \in \Sigma_d} \deg (\partial_{\sigma} \gamma)
   \otimes [\sigma] \in  C_{d}^{\semialg, \BM} (\R^n;\C).$$
This is well-defined, i.e., does not depend on 
the choice of $\Sigma$ or the order of $1$-dimensional faces of $d$-dimensional cones $\sigma$ ($\sigma \in \Sigma_d$).

\begin{rem}
In the definition of weighted tropicalizations, 
 we consider a partial compactification
 $ T_{\Sigma}(\R_{>0}) \times (S^1)^n$
 because the extra $S^1$-factors are needed to define the integrals.
 In the definition of $\Trop(\gamma )$, 
 we do not consider integrals. 
 Since proper push-forward under the map in \Cref{projection R>0 to C:label} commutes with boundary maps, 
  we can use (subsets of) $T_{\Sigma} (\C)$
 instead of (subsets of)
 $ T_{\Sigma}(\R_{>0}) \times (S^1)^n$. 
\end{rem}

Let $\varphi \colon \G_m^m \to \G_m^n$ be a homomorphism,
and $\beta \in C_d^{\semialg, \BM}(\G_m^m(\C); \Q )$
an admissible semi-algebraic chain
such that 
$\varphi_*(\beta) \in C_d^{\semialg, \BM}(\G_m^n(\C); \Q )$
is also admissible (see \Cref{semialgebraic push:label} for $\varphi_*$).
\begin{lem}\label{compatibility wtTrop and pushforward:label}
We have 
$$ \varphi_* (\wtTrop (\beta)) = \wtTrop (\varphi_*(\beta))\in \bigoplus_{p+q=d} C_{p,q}^{\Trop, \BM} (\R^n;\C)
$$
(see \Cref{push tropical chain:label} for $\varphi_* \colon C_{p,q}^{\Trop, \BM} (\R^m;\C) \to C_{p,q}^{\Trop, \BM} (\R^n;\C)$).
\end{lem}
\begin{proof}
Let $\Sigma'$ and $\Sigma$ be unimodular fans in $\R^m$ and $\R^n $
as in \Cref{indep of wt Trop:label}
such that  
$\varphi$ extends to a toric morphism 
  $\varphi \colon T_{\Sigma'}(\C) \to T_{\Sigma} (\C)$.
  Then the induced map 
  $\varphi \colon \overline{\supp (\beta)} \to T_{\Sigma} (\R_{>0}) \times (S^1)^n $
  is proper,
  where $ \overline{\supp (\beta)} $ is 
  the closure
  in $T_{\Sigma'} (\R_{>0}) \times (S^1)^m$.
  Then  
  the assertion follows from \Cref{indep of wt Trop:label} 
  and the fact that proper push-forward is compatible with 
    boundary maps of semi-algebraic chains.
\end{proof}

Let $X \subset (\C^{\times})^n$ be an irreducible complex algebraic subvariety of dimension $d$.
Recall that $\wtTrop (X) \in C_{d,d}^{\Trop, \BM} (\R^n;\C)$
is defined
 (\Cref{def of weights for alg var:label}, Section \ref{sec;trocoho;troK}).
A complex algebraic subvariety 
 $X \subset (\C^{\times})^n$ has a natural orientation, and defines a semi-algebraic chain 
  $[X]  \in  C_{2d}^{\semialg, \BM}( (\C^{\times})^n ; \Z) $.
  By \Cref{algebrac varieties are admissble:label}, $[X]$ is admissible.
  Hence we also have 
  $\wtTrop ([X]) \in \bigoplus_{p+q=2d} C_{p,q}^{\Trop, \BM} (\R^n;\C)$.
  These two coincide.

\begin{prp}\label{remark weight tropicalization of complex algebraic varieties}
We have $\wtTrop([X]) = \wtTrop (X)$.
\end{prp}
\begin{proof}
By the existence of Sch\"{o}n algebraic varieties (\Cref{existence of Schon variety}), 
\Cref{push of wtTrop of alg var:label}, 
 and \Cref{compatibility wtTrop and pushforward:label},
 we may assume that 
there is a  fan structure $\Lambda$ of $\Trop(X)$
such that the closure $\overline{X}^{\C} \subset T_{\Lambda} (\C)$
is Sch\"{o}n compact.
For a cone $\sigma \in \Lambda$, 
the intersection 
$$\overline{X} \cap  (O(\sigma )(\R_{>0})\times (S^1)^n )
        \subset O(\sigma )(\R_{>0})\times (S^1)^n 
         \cong O(\sigma )(\C) \times (S^1)^{ \dim \sigma }$$
is a union of products of complex algebraic varieties in $O(\sigma) (\C)$ and $(S^1)^{\dim \sigma}$, where $\overline{X}$ is the closure in $T_{\Lambda} (\R_{>0}) \times (S^1)^n$.
In particular, $\wtTrop [X]_\sigma \neq 0$ only if $\dim \sigma =d$.
Since the intersections of $\overline{X}^{\C}$ and toric divisors form a simple normal crossing divisor,
for a $d$-dimensional cone $\sigma \in \Lambda$, 
by the residue formula, we have $\wtTrop([X])_\sigma = (-1)^{\frac{d(d-1)}{2}} X^{\C} \cdot \overline{O(\sigma)}$.
Since weights of $\wtTrop (X)$
  are  $ (-1)^{\frac{d(d-1)}{2}} X^{\C} \cdot \overline{O(\sigma)}$ 
   (\Cref{def of weights for alg var:label} and Section \ref{sec;trocoho;troK}),
   the assertion holds.
\end{proof}

\begin{rem}\label{remind face map in HKT}
 Weighted tropicalizations might also be defined 
 using face maps given in \cite[Definition 3.8]{HKT25},
 which are generalizations of intersection products of algebraic subvarieties and torus orbits.
 We do not discuss them further here.
\end{rem}

\begin{rem}
In a companion paper (\cite[Proposition 6.4]{M21}), 
we also show that 
when $\supp (\gamma) \subset X$,
we have $$ \wtTrop(\gamma) \in \bigoplus_{p+q=d} C_{p,q}^{\Trop, \BM}(\Trop (X);\C) .$$
\end{rem}

\section{Behavior of semi-algebraic sets near toric boundaries}\label{subsec partial phasa tropicalizations}

In this section, 
we shall study the behavior of semi-algebraic subsets near toric boundaries,
and prove \Cref{indep of wt Trop:label} and \Cref{indep of Trop 0d components:label} as immediate applications. 
The behavior of semi-algebraic subsets near toric boundaries
 is described roughly by their tropicalizations (i.e., logarithmic limit sets). 
 However, our definition of weighted tropicalizations 
   requires information about angles $S^1$,
   which is lost under tropicalizations. 
Such information can be captured by phase-tropicalizations, i.e., limits under a map 
 $$ (- \epsilon \log, \Id_{(S^1)^n}) 
 \colon (\C^{\times})^n  \cong 
    \R_{>0}^n \times (S^1)^n
     \to 
    \R^n \times (S^1)^n $$
($\epsilon >0$).
 Roughly speaking, 
  the main result (\Cref{global restricted semi-alg trop :label})
  in this section
  describes the structure of 
  phase tropicalizations of semi-algebraic subsets
 ``modulo smaller dimensional parts''
(although we do not discuss phase tropicalizations explicitly).
Phase tropicalizations 
(and phase limits)
of complex algebraic varieties are studied in,  
 e.g., \cite{Mik05}, \cite{NS13}, \cite{KZ18}, \cite{KN21}.

Tropicalizations of semi-algebraic sets 
were previously studied by  
Alessandrini \cite{Ale13} 
and Jell-Scheiderer-Yu \cite{JSY22}.
See also a recent paper \cite{BT26} by Baldi-Telek.
Our study is largely inspired by Alessandrini's work. 
For example, he proved the following. 

\begin{dfn}[Alessandrini \cite{Ale13}]\label{dfn;excep;basic;cone}
The exponential basic cone for  $N_1, \dots  , N_{n-1} \in \R_{>1}$ and $h \in \R_{>0}$
is the set
$$ \{ a=(a_i)_{i=1}^{n} \in (0,h]^{n} \mid  a_i \leq a_{i+1}^{N_i} \ (1 \leq i \leq n-1)\}.$$
\end{dfn}

\begin{lem}[{Alessandrini \cite[Lemma 3.2]{Ale13}}] \label{Remark on definable set and exponential cone}
A semi-algebraic subset $C$ of $ \R_{>0}^n$
contains some exponential basic cone or 
does not intersect with some exponential basic cone.
\end{lem}

A local version (\Cref{local ver of asymp semialg:label}) of the main result (\Cref{global restricted semi-alg trop :label}) can be considered as its generalization.

In Subsection \ref{sub:local_structure_of_phase_tropicalizations},
 we shall state the main result (\Cref{global restricted semi-alg trop :label}) in this section, 
and prove \Cref{indep of wt Trop:label}. 
The main result 
will be proved using its local version (\Cref{local ver of asymp semialg:label}) 
in Subsection \ref{sub:a_local_version_of_the_main_result}.
In Subsection \ref{local version a_simple_case}, 
we will prove a simple case (\Cref{cor of lem;standpos;g_i;ENh}) of the local version.
In Subsection \ref{Local case:local},
we will prove the local version in full generality.

In this section, 
to simplify notation, instead of semi-algebraic subsets in 
$(\C^{\times})^n \cong \R_{>0}^n \times (S^1)^n$, 
we consider those in 
$\R_{>0}^n \times \R^m$ ($m \in \Z_{\geq 0}$).

\subsection{The main result}\label{sub:local_structure_of_phase_tropicalizations}
In this subsection, 
we shall state the main result (\Cref{global restricted semi-alg trop :label}, \Cref{C case local restricted semi-alg trop :label}) in this section, 
and prove \Cref{indep of wt Trop:label}.

Before stating the main result, we fix some notation.

Let $\sigma \subset \R^n$ be a cone.
Then 
the cone $\sigma $ is also a rational cone in $ \R \cdot \sigma$. 
Let $T_{\sigma \subset \R \cdot \sigma} (\R_{>0})$
denote the corresponding non-negative affine toric variety of dimension $\dim \sigma$. 
We also put its closed stratum $O(\sigma \subset \R \cdot \sigma) (\R_{>0})$, which is a point.
 We put 
    $$ \exp (- \cdot ) \colon \R^n \ni (a_i)_i 
       \mapsto (\exp (- a_i))_i  \in  \R_{>0}^n$$
    a component-wise map.
Then $\exp (- \R \cdot \sigma) \cong \R_{>0}^{\dim \sigma}$
is the dense torus of $T_{\sigma \subset \R \cdot \sigma } (\R_{>0})$.   
\begin{rem}\label{nbd of Osigma in Rsigma:label}
The closure $\overline{ \exp (- \sigma) }$ of $\exp (- \sigma)$ is a neighborhood of $O(\sigma \subset \R \cdot \sigma) (\R_{>0})$ in 
$T_{\sigma \subset \R \cdot \sigma } (\R_{>0})$. 
Moreover, for $a \in \relint \sigma$, 
the collection
$\{  \overline{ \exp (- (\sigma + R \cdot a) ) }\}_{ R >1 } $ is a neighborhood basis of $O(\sigma \subset \R \cdot \sigma) (\R_{>0})$, 
where $+$ is the Minkowski sum.
\end{rem}

An isomorphism  
induced by a splitting
$$ (\Z^n \cap \R \cdot \sigma) \times (\Z^n / (\Z^n \cap \R \cdot \sigma))
    \cong \Z^n$$  
induces 
a homeomorphism  
$$ T_{\sigma \subset \R \cdot \sigma } (\R_{>0})
     \times O(\sigma) (\R_{>0})
   \cong T_{\sigma} (\R_{>0}) ,$$  
which restricts to homeomorphisms 
\begin{align*}
\exp (- \R \cdot \sigma) \times O(\sigma) (\R_{>0}) & \cong \R_{>0}^n , \\
O(\sigma \subset \R \cdot \sigma) (\R_{>0}) \times O(\sigma) (\R_{>0}) 
& \cong O(\sigma) (\R_{>0}).
\end{align*}
We identify both sides.

We introduce the notion of semi-algebraic subsets simple near a stratum. 
Roughly speaking, these are semi-algebraic subsets 
  that look like 
 $\exp (- \sigma ) \times U$ near $O( \sigma )(\R_{>0})  \times\R^m$ 
 modulo semi-algebraic subsets having smaller dimensional intersections with $O( \sigma )(\R_{>0})  \times\R^m$,
for some semi-algebraic subset $U \subset O( \sigma )(\R_{>0})  \times\R^m$.

\begin{dfn}\label{dfn like the excep cone:label}
Let $\sigma \subset \R^n$ be a cone, 
    and  $W \subset \R_{>0}^n \times \R^m$ a semi-algebraic subset of dimension $d$.
We say that $W$ is 
  \emph{simple near a stratum $O( \sigma )(\R_{>0})  \times \R^m$}
   if 
   there is a semi-algebraic subset $U\subset \overline{W} 
        \cap 
        ( O(\sigma) (\R_{>0})  \times \R^{m}  )$
  such that 
  \begin{itemize}
     \item we have
         $$ \dim ( \overline{W} 
        \cap 
        ( O(\sigma) (\R_{>0})  \times \R^{m}  ) \setminus U) 
          \leq d - \dim \sigma -1, $$
          and 
     \item for any $b \in U$, 
           there exist an open neighborhood $U_b $ of $b$ 
                 in $\overline{W}$
            and a continuous semi-algebraic map
               $$\psi_b \colon  O(\sigma) (\R_{>0})  \times \R^{m}   
                  \to  \R^{d - \dim \sigma }$$
           such that 
            \begin{itemize}
               \item $U_b \cap (\R_{>0}^n \times \R^m) \subset W$,
               \item 
           the restriction of 
             $\Id_{ T_{\sigma \subset \R \cdot \sigma}(\R_{>0}) } \times \psi_b$ to $U_b$ is a homeomorphism 
              onto its image, 
             and
             \item  $\Id_{ T_{\sigma \subset \R \cdot \sigma}(\R_{>0}) } \times \psi_b (U_b)$ is a neighborhood of $\Id_{ T_{\sigma \subset \R \cdot \sigma}(\R_{>0}) } \times \psi_b (b)$ 
             in $T_{\sigma \subset \R \cdot \sigma}(\R_{>0}) \times \R^{d - \dim \sigma}$,
            \end{itemize}
  \end{itemize}
   where $\overline{W}$ is  the closure in 
      $T_{\sigma \subset \R \cdot \sigma}(\R_{>0}) \times O(\sigma) (\R_{>0}) \times \R^m $. 
\end{dfn}

\begin{lem}\label{like the exponential cone restriction to smaller cones:label}
Let $W \subset \R_{>0}^n \times \R^m$
   be  a semi-algebraic subset 
    simple near $O(\sigma) (\R_{>0}) \times \R^m$.
  Then for a cone $\tau \subset \sigma$ such that $\relint \tau \subset \relint \sigma$, 
  the semi-algebraic subset
  $ W  $ is also 
    simple near $O(\tau) (\R_{>0}) \times \R^m$.
\end{lem}
\begin{proof}
Recall that 
we have a natural map 
$$ \Phi_0 \colon  T_{\tau \subset \R \cdot \tau} (\R_{>0}) \times \R_{>0}^{\dim \sigma - \dim \tau}
  \to  T_{\sigma \subset \R \cdot \sigma} (\R_{>0})
  $$ 
  extending $ \exp (- \R \cdot \tau) \times \R_{>0}^{\dim \sigma - \dim \tau} \cong \exp (- \R \cdot \sigma)$
  and a natural map
$$ \Phi \colon  T_{\tau \subset \R \cdot \tau} (\R_{>0}) \times O(\tau ) (\R_{>0}) \times \R^m
  \to  T_{\sigma \subset \R \cdot \sigma} (\R_{>0}) \times O(\sigma ) (\R_{>0}) \times \R^m.
  $$ 
  Under an identification
$$ O(\tau ) (\R_{>0}) \cong \R_{>0}^{\dim \sigma - \dim \tau} \times O(\sigma) (\R_{>0})$$
(\Cref{fibration of O(sigma)(R>0) subcone:label}), 
we have $\Phi = \Phi_0 \times \Id_{ O(\sigma) (\R_{>0}) \times \R^m}$.

We put $\overline{W}^{\tau}$ the closure in $T_{\tau \subset \R \cdot \tau} (\R_{>0}) \times O(\tau ) (\R_{>0}) \times \R^m$.
We take 
$\R_{>0}^{\dim \sigma - \dim \tau} \times U$ in $O(\tau )(\R_>0) \times \R^m$. 
Then by \Cref{general facts concerning phase trop'n:label}, 
we have 
 $$ \dim ( \overline{W}^{\tau} \cap (O(\tau ) (\R_{>0}) \times \R^m) \setminus \R_{>0}^{\dim \sigma - \dim \tau} \times U ) 
 \leq d - \dim \tau -1. $$
For $(x,b) \in \R_{>0}^{\dim \sigma - \dim \tau} \times U$, 
we take 
$$ \Id_{\R_{>0}^{\dim \sigma - \dim \tau}} \times \psi_b 
  \colon O(\tau ) (\R_{>0}) \times \R^m \to \R^{d - \dim \tau}, $$
  and we put
  $\tilde{U}_b:= \Phi^{-1}(U_b) \cap \overline{W}^{\tau}$.
  We may assume that  $\Id_{T_{\sigma \subset \R \cdot \sigma } (\R_{>0})} \times \psi_b  (U_b)$ is open. 
  We put the inverse of 
  the homeomorphism 
  $$ \Id_{T_{\sigma \subset \R \cdot \sigma } (\R_{>0})} \times \psi_b \colon 
  U_b 
    \cong 
        \Id_{T_{\sigma \subset \R \cdot \sigma } (\R_{>0})} \times \psi_b  (U_b) $$
        by $(x,y) \mapsto (x, h(x,y))$.
  Then we get a homeomorphism 
  $$ \Id_{T_{\tau \subset \R \cdot \tau } (\R_{>0})} \times \Id_{\R_{>0}^{\dim \sigma - \dim \tau}} \times \psi_b
      \colon 
  \tilde{U}_b 
    \cong  (\Phi_0 \times \Id_{\R^{d - \dim \sigma}})^{-1} 
       ( \Id_{T_{\sigma \subset \R \cdot \sigma } (\R_{>0})} \times \psi_b  (U_b) )$$
   whose inverse is given by 
     $(x_1,x_2,y) \mapsto (x_1,x_2, h(\Phi_0 (x_1,x_2), y))$.
  Therefore,  
  the semi-algebraic subset
  $ W  $ is also 
    simple near $O(\tau) (\R_{>0}) \times \R^m$.
\end{proof}

\begin{rem}\label{wtTrop for like excep cones:label}
We assume that
  $\sigma$ is unimodular, 
 $W$ is
  simple near  $O( \sigma )(\R_{>0})  \times \R^m$,
  and is 
 equipped with an orientation, 
  giving a semi-algebraic chain 
  $[W] \in C_d^{\semialg, \BM} (\R_{>0}^n \times \R^m;\Z )$.
We define $\partial_{\sigma}$ in the same way as $(\C^{\times})^n \cong \R_{>0}^n \times (S^1)^n$ (Section \ref{subsection overview of semi-algebraic construction}).
 Let $\tau \subset \R^n$  be a unimodular cone 
    such that $\relint \tau \subset \relint \sigma$
     and $\dim \tau = \dim \sigma$.
     Then  
     by \Cref{like the exponential cone restriction to smaller cones:label}, 
   the semi-algebraic chain 
    $\partial_\tau [W] $
  does not depend on the choice of the order of $1$-dimensional faces of $\tau$ (up to suitable signs),
  and 
  we have 
  $$ \partial_\tau [W] =\partial_\sigma [W]
      = [\overline{U}] $$
      (up to suitable sign).
\end{rem}

The following is the main result in this section.

\begin{thm}\label{global restricted semi-alg trop :label}
Let $V \subset \R_{>0}^n \times \R^m$ be a closed semi-algebraic subset of dimension $d$.
We assume that $\pr_{\R^m}(V)  \subset \R^m$
is bounded,
where $ \pr_{\R^m} \colon  \R_{>0}^n \times \R^m \to \R^m $
is the projection.
Then 
there is
   a unimodular  fan  $\Sigma$ in $\R^n$ 
   such that
   the closure $\overline{V}$ in $T_{\Sigma}(\R_{>0}) \times \R^m $ is compact, 
   and for a cone $\sigma \in \Sigma$, 
   the semi-algebraic subset $V$ is
   a finite disjoint union 
   of semi-algebraic subsets of dimension $d$ simple near $O(\sigma) (\R_{>0}) \times \R^m$.
\end{thm}

Proof of \Cref{global restricted semi-alg trop :label}
will be given using its local version (\Cref{local ver of asymp semialg:label}) 
in Subsection \ref{sub:a_local_version_of_the_main_result}.

The following is a special case.
\begin{cor}\label{C case local restricted semi-alg trop :label}
Let $V \subset (\C^{\times})^n $ be a closed semi-algebraic subset of dimension $d$.
Then 
there is  
   a unimodular  fan  $\Sigma$ in $\R^n$ 
   such that 
   the closure $\overline{V}$ in $T_{\Sigma}(\R_{>0}) \times (S^1)^n $ is compact, 
   and for a cone $\sigma \in \Sigma$,
   the semi-algebraic subset $V$
   is 
    a finite disjoint union 
   of semi-algebraic subsets  of dimension $d$ simple near $O(\sigma) (\R_{>0}) \times  (S^1)^n$.
\end{cor}

\begin{rem}
Note that  semi-algebraic subsets 
with smaller dimensional intersections with strata
do not affect simplicity near strata.
\end{rem}

\begin{exam}
We shall use notation in \Cref{exam wt Trop:label}.
Let 
$$ V (\C) := \{ (x,y) \mid x+y+1 =0 \} \subset (\C^{\times})^2$$
be the projective line minus $3$ points, 
and $\Sigma$ be the unimodular fan corresponding to a toric variety $\P^2  $.
Then 
the closure $\overline{V}$ of $V(\C)$ in $T_{\Sigma} (\R_{>0}) \times (S^1)^2$
is homeomorphic to a pair of pants.
This $\Sigma$ satisfies the assertion of \Cref{C case local restricted semi-alg trop :label}.
For each $1$-dimensional cone $l \in \Sigma$, 
we have 
$$ \overline{V} \cap (O(l)(\R_{>0}) \times (S^1)^2)
   \cong S^1 \times \{ -1 \in \C^{\times} \}$$
(\Cref{exam wt Trop:label}),
   and we can put $\psi = \psi_b$ 
   the product of 
a projection of $ S^1 $ to $[-1,1] \subset \R$ 
and the projection of $ \C^{\times} $ to a point 
for almost all $b \in \overline{V} \cap (O(l)(\R_{>0}) \times (S^1)^2)
  $.
\end{exam}

\begin{rem}\label{refinement of nice fan:label}
As a corollary of \Cref{like the exponential cone restriction to smaller cones:label}, 
any unimodular refinement of $\Sigma$ in \Cref{global restricted semi-alg trop :label}
satisfies the assertion in \Cref{global restricted semi-alg trop :label}.
\end{rem}

We prove \Cref{indep of wt Trop:label}  using \Cref{global restricted semi-alg trop :label}.
\begin{proof}[Proof of \Cref{indep of wt Trop:label}]
We write $\gamma = \sum a_P [P]$ for some oriented semi-algebraic subsets $P $.
For each $P$, 
let  $\Sigma_P $ be a unimodular fan as in \Cref{C case local restricted semi-alg trop :label}, refining a fan for which the closure of $\supp \gamma$  is admissible (\Cref{blow-up of admissible is also admissible}).
By \Cref{refinement of nice fan:label}, we may assume that 
$\Sigma_P$ does not depend on $P$. Let $\Sigma $ denote it.
Then for 
cones $\sigma \in \Sigma$ and $\tau \subset \sigma$
    such that $\relint \tau \subset \relint \sigma$
     and $\dim \tau = \dim \sigma$ (with compatible orientations), 
by \Cref{wtTrop for like excep cones:label}, 
we have 
$$   
 \partial_\tau \gamma 
  =  \partial_\tau (\sum_P a_P [P])  
            =    \partial_\sigma (\sum_P a_P [P]) 
            =    \partial_\sigma \gamma. $$
\end{proof}

\begin{proof}[Proof of \Cref{indep of Trop 0d components:label}]
\Cref{indep of Trop 0d components:label} can be proven in the same way as \Cref{indep of wt Trop:label},
except that 
 we do not require the admissibility of the closure of $\supp \gamma$.
 By \Cref{dfn like the excep cone:label} and \Cref{C case local restricted semi-alg trop :label}, 
 the closure of $\supp \gamma$ does not intersect 
   $O(\sigma) (\R_{>0}) \times (S^1)^n$
   with $\dim \sigma >d$.
   Hence we may replace $\Sigma$ by its $d$-skeleton.
\end{proof}

\subsection{A local version of the main result} 
\label{sub:a_local_version_of_the_main_result}

In this subsection, 
we shall state a local version (\Cref{local ver of asymp semialg:label}) of the main result (\Cref{global restricted semi-alg trop :label}) in this section, 
and prove the main result (\Cref{global restricted semi-alg trop :label}). 
Proof of the local version will be given in 
Subsection \ref{Local case:local}.

Let $1 \leq r \leq n$ be an integer, 
and  $l_1, \dots, l_r \in \R^n$ be $\R$-linearly independent elements.
For each $0 \leq k \leq r$,
we put  $Q_k = Q_k (l_1,\dots, l_r)$ 
   the minimal $\Q$-vector subspace  of $\Q^n$ such that 
  $\R \langle l_1,\dots, l_k \rangle \subset \R \cdot Q_k$.
  We assume that for any $1 \leq k \leq r-1$, 
  we have $l_{k+1} \notin \R \cdot Q_k$.

Let  $P_i  \subset \R \cdot Q_i $ ($1 \leq i \leq r$)
be a rational polyhedron
 which is  a neighborhood of $l_i$ in $\R \cdot Q_i$.
 (In particular, $\dim P_i = \dim Q_i$.)
For $\epsilon = (\epsilon_i)_{i=2}^r \in \Q_{>0}^{r-1}$,
  we put 
   \begin{align*}
    P(\epsilon) := (P_1,\dots,P_r) (\epsilon) := &
      \R_{\geq 0} 
      \Conv \big( \bigcup_{i=1}^r 
                      \big(
                        P_{1} + 
                        \sum_{k=2}^i
                        \big(\prod_{j=2}^k \epsilon_j\big) 
                        P_{k}
                      \big)
               \big)  
    \end{align*} 
   a rational cone,
  where $\Conv$ means the convex hull,
  and sums are Minkowski sums, 
  i.e., for $A ,B \subset \R^n$, 
    $$A+B:= \{ a+b \in \R^n  \mid a \in A, \ b \in B \}.$$
 For $1 \leq s \leq r$, we also put 
   \begin{align*}
    P_{\leq s}(\epsilon_{\leq s}) := & 
      \R_{\geq 0} \Conv \big( \bigcup_{i=1}^s 
                      \big(
                        P_{1} + 
                        \sum_{k=2}^i
                        \big(\prod_{j=2}^k \epsilon_j\big) 
                        P_{k}
                      \big)
               \big). 
  \end{align*}
  We also put $P_{\leq 0}:= \{ 0 \}$.
  We have $\dim P_{\leq s}(\epsilon_{\leq s})  = \dim Q_s$.

  \begin{rem}\label{properties of P epsilon :label}
    Let $P_{i}'  ,  P_i$ ($ 1 \leq i \leq r$)
     be rational polyhedra 
      which are neighborhoods of $l_i$ in $\R \cdot Q_i$,
       and satisfy $P_{i}'  \subset \relint  P_i$,
      and $0< \epsilon_i' < \epsilon_i$ ($ 2 \leq i \leq r$) positive rational numbers.
  \begin{itemize}
    \item For $ 1 \leq i \leq r$, 
      we have 
      \begin{align*}
           P'_{\leq i} (\epsilon'_{\leq i}) & \subset  P_{\leq i}(\epsilon_{\leq i}), \\
        \relint P'_{\leq i} (\epsilon'_{\leq i} ) & \subset \relint P_{\leq i} (\epsilon_{\leq i} ).
      \end{align*}
         In particular, since $\dim P'_{\leq i} (\epsilon'_{\leq i}) = \dim P_{\leq i} (\epsilon_{\leq i}) = \dim Q_i$, 
         we have 
         a homeomorphism 
         $$ O(P'_{\leq i} (\epsilon'_{\leq i})) (\R_{>0})
            \cong
          O(P_{\leq i} (\epsilon_{\leq i})) (\R_{>0})$$
          (\Cref{fibration of O(sigma)(R>0) subcone:label}).
  \item For a face $\sigma \subset P' (\epsilon') $, 
  we have 
   $$ \relint \sigma \subset 
          \relint P_{\leq s} (\epsilon_{\leq s}) ,$$
          for some $0 \leq s \leq r$.
        In particular, by \Cref{like the exponential cone restriction to smaller cones:label},
         a semi-algebraic subset $W$ simple near  
       $O( P_{\leq s} (\epsilon_{\leq s}) ) (\R_{>0}) \times \R^m$  
         is simple near  
         $O( \sigma ) (\R_{>0}) \times \R^m$.
  \end{itemize}
  \end{rem}

\begin{prp}\label{local ver of asymp semialg:label}
Let $V \subset \R_{>0}^n \times \R^m$ be a closed semi-algebraic subset of dimension $d$.
We assume that  $\pr_{\R^m} (V)  \subset  \R^m$
is bounded,
where $ \pr_{\R^m} \colon 
 \R_{>0}^n 
          \times \R^m
          \to  \R^m $
is the projection.
Then 
for 
 sufficiently small $\epsilon_2,\dots,\epsilon_r \in \Q_{>0}$
 and 
 rational polyhedra 
$P_{i}  \subset \R \cdot Q_i$ ($ 1 \leq i \leq r$)
 which are sufficiently small neighborhoods of $l_i$ in $\R \cdot Q_i$, 
the semi-algebraic subset $V$
is  a finite disjoint union of semi-algebraic subsets of dimension $d$
simple near $O(P(\epsilon))(\R_{>0}) \times \R^m$.
\end{prp}

Proof of \Cref{local ver of asymp semialg:label}
will be given in 
Subsection \ref{Local case:local}.

We shall prove \Cref{global restricted semi-alg trop :label}
using \Cref{local ver of asymp semialg:label} 
and \Cref{lem;cptness;S^n-i}.

  \begin{rem}\label{Pepsilon reduction:label}
   Let $1 \leq s \leq r-1$ be an integer.
   We put 
   $$ \pr \colon  \R^n \to \R^n / \R \cdot Q_s =  \R^n / \R \cdot  P_{\leq s}(\epsilon_{\leq s}) $$
   a projection.
  Then 
  we have the following.
  \begin{itemize}
    \item $\pr(l_{s+1}), \dots, \pr (l_r)$ are $\R$-linearly independent.
    \item For $s+1 \leq i \leq r$,
    the vector space 
  $\pr (Q_i)$ 
  is
   the minimal $\Q$-vector subspace  of $\Q^n / Q_s$ such that 
  $\R \langle \pr (l_{s+1}) ,\dots, \pr(l_i) \rangle \subset \R \cdot \pr (Q_i)$.
  We have $\dim \pr (Q_i) =  \dim Q_i - \dim Q_s $.
  \item
    For $s+1 \leq i \leq r$,
the rational polyhedron 
  $ \pr (P_{i})  \subset \R \cdot \pr (Q_i) $
is a neighborhood of $\pr(l_i)$ in $\R \cdot  \pr (Q_i)$.
\item 
We have 
$$ \pr (P(\epsilon))
    = (\pr (P_{s+1}), \dots, \pr (P_r)) ((\epsilon_j)_{j= s+2}^r).$$
In particular, we have a natural homeomorphism
$$ T_{\pr (P(\epsilon))} (\R_{>0})
   \cong \overline{ O(P_{\leq s} (\epsilon_{\leq s})) (\R_{>0}) }
     ,$$
   where the overline is the closure in $T_{P(\epsilon)} (\R_{>0})$.
  Of course, under this homeomorphism, we have 
  $$ O(\pr (P(\epsilon))) (\R_{>0})
   \cong O(P (\epsilon)) (\R_{>0}) .$$
  \end{itemize}
  \end{rem}

\begin{lem}\label{lem;cptness;S^n-i}
For each tuple $L=(l_1,\dots , l_r)$ with $1 \leq r \leq n$ of $\R$-linearly independent elements $l_1, \dots, l_r \in \R^n$ 
such that 
  for any $1 \leq k \leq r-1$, 
  we have $l_{k+1} \notin \R \cdot Q_k (l_1,\dots,l_r)$,
  and $ Q_r (l_1,\dots,l_r) =\Q^n$,
  we fix 
 rational polyhedra
$P_{L,i} \subset \R \cdot Q_i (l_1,\dots,l_r)$ ($1 \leq i \leq r$)
each of 
 which is  a neighborhood of $l_i$ in $\R \cdot Q_i (l_1,\dots,l_r)$, 
 and fix 
 an $(r-1)$-tuple $\epsilon_L= (\epsilon_{L,2}, \dots,\epsilon_{L,r} ) \in \Q_{>0}^{r-1}$.
Then there exist finitely many tuples $L_1, \dots , L_s$
such that   
$$\R^n = \bigcup_{j=1}^s P_{L_j}(\epsilon_{L_j}) .$$
\end{lem}  
\begin{proof}
When $n=1$, the assertion is trivial.
In general, the assertion follows from induction on $n$ and the compactness of $S^{n-1}$ in the following way.
Let $a \in \R^n \setminus \{ (0,\dots,0) \}$.
We put $Q_a \subset \Q^n$ the smallest $\Q$-vector space 
 such that $a \in \R \cdot Q_a$.
We assume that $Q_a \neq \Q^n$.
The projection $ \pr_a \colon \R^n \to \R^n/ \R \cdot Q_a $ 
gives a surjection  from
the set of 
$L = (l_1,\dots, l_r)$ in $\R^n$ satisfying the properties in the assertion with $l_1 =a$
to the same set but in $\R^n/ \R \cdot Q_a$ without any restriction on the first term.
($L$ maps to $\pr_a (L):= (\pr_a(l_2),\dots, \pr_a(l_r)) $).
 Then by the induction hypothesis, 
 there exist
 finitely many tuples $L_1 =(l_{1,i})_i, \dots , L_s =(l_{s,i})_i$ 
 with $l_{j,1}=a$ ($1 \leq j \leq s$)
such that   
$\bigcup_{j=1}^s \pr_a (P_{L_j}(\epsilon_{L_j}) )  = \R^n/ \R \cdot Q_a$.
Since for any $1 \leq j \leq s $, the polyhedron $P_{L_j,1}$ is a neighborhood of $a$ in $\R \cdot Q_a$, 
the union 
$\bigcup_{j=1}^s P_{L_j}(\epsilon_{L_j}) $ is a neighborhood of $a$ in $\R^n$.
When $Q_a= \Q^n$, then $P_L(\epsilon_L)$ for $L=(a)$ 
   is a neighborhood of $a$ in $\R^n$.  
Since $P_L(\epsilon_L)$ is a cone, by the compactness of $S^{n-1}$,
the assertion holds.
\end{proof}

\begin{proof}[Proof of \Cref{global restricted semi-alg trop :label}] 
For $1 \leq  r \leq s \leq n$ and an $s$-tuple $L=(l_1,\dots , l_s)$ of $\R$-linearly independent elements $l_1, \dots, l_s \in \R^n$
with $l_{k+1} \notin \R \cdot Q_k (L)$ ($1 \leq k \leq s-1$) 
    and $Q_s = \Q^n$, 
  there exist 
 sufficiently small $\epsilon_{2},\dots,\epsilon_{r} \in \Q_{>0}$
 and 
 rational polyhedra 
$P_{i}  \subset \R \cdot Q_i (L)$ ($ 1 \leq i \leq r$)
as in \Cref{local ver of asymp semialg:label}.
We can take $\epsilon_i $ ($2 \leq i \leq s$) and $P_i$ ($1 \leq i \leq s$) independent of $r$.
By  \Cref{properties of P epsilon :label}, 
we may assume that for any face $\sigma \subset (P_1,\dots,P_s) (\epsilon)$, 
the semi-algebraic subset $V$
is  a finite disjoint union of semi-algebraic subsets
simple near $O(\sigma) (\R_{>0}) \times \R^m$.
  By \Cref{lem;cptness;S^n-i}, 
  the Euclidean space
   $ \R^n $ is covered by finitely many $P(\epsilon)$.
   Let $\Sigma$ be a complete unimodular fan such that 
       each $P(\epsilon)$   is a union of some cones in $\Sigma$.
       Then 
   by \Cref{like the exponential cone restriction to smaller cones:label}, 
   this $\Sigma$  satisfies the assertion.
\end{proof}

\subsection{A simple case}\label{local version a_simple_case}
In this subsection, 
we will prove a simple case of \Cref{local ver of asymp semialg:label}.
The general case will be proved in 
Subsection \ref{Local case:local}.

We use notation in Subsection
 \ref{sub:a_local_version_of_the_main_result}.
Let $1 \leq r \leq n$ be an integer, 
and  $l_1, \dots, l_r \in \R^n$ be $\R$-linearly independent elements.
$Q_k$ is
   the minimal $\Q$-vector subspace  of $\Q^n$ such that 
  $\R \langle l_1,\dots, l_k \rangle \subset \R \cdot Q_k$.
  We assume that for any $1 \leq k \leq r-1$, 
  we have $l_{k+1} \notin \R \cdot Q_k$.
 We assume that  $\dim Q_r = n$. 

 We start with an elementary discussion.
For $a_i \in \R^n$ ($1 \leq i \leq r$), 
we put 
$$ (a_1,\dots,a_r) \colon \Z^n \ni m \mapsto ( (a_i,m) )_{i=1}^r  \in \R^r, $$
where $(a_i,m) \in \R$ is the standard inner product of $\R^n$.
 Then for $m_1, m_2 \in \Z^n$ and $1 \leq k \leq r$, 
    we have 
        $(l_1,\dots,l_k)(m_1) =(l_1,\dots,l_k)(m_2)$
        if and only if $(a,m_1)= (a,m_2)$ for any $a \in \R \cdot Q_k$.
Let $D \subset \Z^n$ be a (non-empty) finite subset. 
Since $Q_r =\Q^n$,
  there exists a unique element $m_{\min} \in D$
such that $(l_1,\dots,l_r) (m_{\min}) \in \R^r $ is minimal in
 $(l_1 , \dots, l_r) (D)   $ with respect to the lexicographic order.

\begin{lem}
 There exist rational polyhedra $P_{i,D}  \subset \R \cdot Q_i$ ($ 1 \leq i \leq r$)
 which are neighborhoods of $l_i$ in $\R \cdot Q_i$
 such that 
   for $p_i \in P_{i,D} $ ($ 1 \leq i \leq r$), 
   an integer $1 \leq k \leq r$,
   and $m \in D$, 
   an element
     $(p_1,\dots,p_k)(m) \in \R^k$ 
     is a minimal element in $(p_1, \dots, p_k) (D)$
     if and only if $(l_1,\dots,l_k)(m)$ is minimal in $(l_1,\dots,l_k)(D)$ 
     (i.e., 
     $$(l_1,\dots,l_k)(m) = (l_1,\dots,l_k)(m_{\min}) ).$$
\end{lem}

\begin{proof}
  We shall construct such $P_{i,D}$ inductively.
  We assume that $P_{i,D}$ is given for $ 1 \leq i \leq k-1$.
  Let $v_1,\dots,v_{\dim Q_k - \dim Q_{k-1}}$ be elements in $Q_k$
  whose images in $Q_k / Q_{k-1}$ form a basis.
  We write $l_k = \sum_{j=1}^{\dim Q_k - \dim Q_{k-1}} a_j v_j + l_k'$
    ($a_j \in \R$, $l_k' \in \R \cdot Q_{k-1}$).
  Let $m \in D$ be such that  
  $$ (l_1,\dots,l_{k-1})(m) = (l_1,\dots,l_{k-1})(m_{\min})$$
  (i.e., by induction, 
     $(p_1,\dots,p_{k-1})(m) \in \R^{k-1}$  is minimal  in $(p_1,\dots,p_{k-1})(D)$),
     and 
   $$ (l_1,\dots,l_{k})(m) > (l_1,\dots,l_{k})(m_{\min}) . $$
     Then 
  we have $(l_k',m) = (l_k',m_{\min})$, 
  and 
   $$(\sum_{j=1}^{\dim Q_k - \dim Q_{k-1}} a_j v_j,m) > (\sum_{j=1}^{\dim Q_k - \dim Q_{k-1}} a_j v_j,m_{\min}).$$
   Since $D$ is finite, small perturbations of $a_j$ give
      the same inequality  for all such $m \in D$.  
  Let $P_{k,D} \subset \R \cdot Q_k$ be a bounded rational polyhedron which is a neighborhood of $l_k$
  whose image in $\R \cdot Q_k / \R \cdot Q_{k-1}$ under the projection
   is a sufficiently small neighborhood of the image of $l_k$.
   Then 
     $(p_1,\dots,p_k)(m_{\min}) \in \R^k$ 
     is a minimal element in $(p_1, \dots, p_k) (D)$.
   Recall  that when 
     $$(l_1,\dots,l_k)(m) = (l_1,\dots,l_k)(m_{\min}),$$
   we have $p(m) =p(m_{\min})$ for any $p \in \R \cdot Q_k$.
   Hence this $P_{k,D}$ is a required one.
\end{proof}

In particular, 
  the element
     $(p_1,\dots,p_r)(m_{\min}) \in \R^r$ 
     is a unique minimal element in $(p_1, \dots, p_r) (D)$.
  Since $D$ is finite, 
 by the definition of the lexicographic order, 
 for 
   $ p_i \in P_{i,D}$ and 
 sufficiently small $\epsilon_2,\dots,\epsilon_r  \in \Q_{>0}$, 
 the real number 
 $(\sum_{i=1}^r (\prod_{j=2}^i \epsilon_j) p_i, m_{\min}) \in \R$
 is a unique minimal element in 
 $( \sum_{i=1}^r (\prod_{j=2}^i \epsilon_j) p_i ,D) \subset \R$.

Let
$$Z := \{ (x,y) \in \R_{>0}^n \times \R^m \mid f_j(x,y)\geq 0  \ (j \in J) \}$$
be a semi-algebraic subset 
 defined by finitely many non-zero polynomials $f_j$ ($j \in J$). 
   We apply the above discussion to $f_j$.
  For each $j \in J$, 
  there exists a finite set $D_j \subset \Z^n$
  such that 
   $$ f_j (x,y) = \sum_{m_j \in D_j} x^{m_j} g_{m_j} (y) $$
   for some non-zero polynomials $g_{m_j} (y)$,
   where for $m_j= (m_{j,i})_{i=1}^n$, we put $x^{m_j}:= \prod_{i=1}^n x_i^{m_{j,i}}$.
  Let $m_{j,\min} \in D_j $ be such that
   $(l_1,\dots,l_r) (m_{j, \min})$ is minimal in $(l_1 , \dots, l_r) (D_j) $.
   Then we have 
   $$ f_j (x,y) = x^{m_{j,\min}}
              ( g_{m_{j,\min } } (y) 
               + \sum_{m_{j,\min} \neq m_j \in D_j}
                   x^{m_j -m_{j,\min}} g_{m_j} (y)  ).
               $$
  We put $g_j := g_{m_{j,\min}}$.

\begin{lem}\label{easy lemma:label}
  Let $\epsilon_2,\dots, \epsilon_r  \in \Q_{>0}$ be sufficiently small rational numbers.
  Then 
  for a compact subset $C \subset \R^m$, 
  the number $$\sum_{m_{j,\min} \neq m_j \in D_j}
                   x^{m_j -m_{j,\min}} g_{m_j} (y)$$
    converges to $0$ uniformly 
    for 
    $ y \in C$
     when $ x \in \R_{>0}^n (\subset T_{ P_{D_j}   (\epsilon) } (\R_{>0}) ) $
      converges to $O( P_{D_j}   (\epsilon) )(\R_{>0})$.
\end{lem}
Recall that 
since $Q_r = \Q^n$ 
(i.e., the cone 
$ P_{D_j}   (\epsilon) $
is $n$-dimensional), 
the closed orbit
 $O(P_{D_j}  (\epsilon) )(\R_{>0})$
 is a point, 
 and  
the collection
$\{  \overline{ \exp (- (P_{D_j}   (\epsilon) + h \cdot a) ) }\}_{ h >1 } $ is a neighborhood basis of it, 
where $a \in \relint P_{D_j}   (\epsilon)$ is a fixed element
(\Cref{nbd of Osigma in Rsigma:label}).

\begin{proof}
  Since $\epsilon_i$ ($ 2 \leq i \leq r$) are sufficiently small, 
  for 
   $ p_i \in P_{i,D_j}$, 
 the real number 
 $(\sum_{i=1}^r \prod_{j=2}^i \epsilon_j p_i, m_{j,\min}) \in \R$
 is a unique minimal element in 
 $( \sum_{i=1}^r \prod_{j=2}^i \epsilon_j p_i ,D_j) \subset \R$.
 More precisely, 
    for 
  $m_j \in D_j \setminus \{ m_{j,\min} \}$, 
  we have 
  $$ \inf_{ p \in    (P_{D_j}   (\epsilon) +  a) } (p, m_{j} - m_{j,\min}) >0  .$$
  Hence 
  the number
    $ x^{m_j-m_{j,\min}}$
  uniformly  converges to $0$ 
  for
    $$x \in  \exp (- (P_{D_j}   (\epsilon) + h \cdot a) )  $$
               when $h >1$ goes to $ \infty$,
    i.e., when $x $
      converges to $O((P_{1,D_j} ,\dots, P_{r,D_j} )  (\epsilon) )(\R_{>0})$.
\end{proof}

We put 
\begin{align*}
Z_{(l_1,\dots,l_r),+} := & \{y   \in  \R^m 
\mid g_j(y)>0 \text{ for any } j \in J \} , \\
Z_{(l_1,\dots,l_r),-}:=  & \{y   \in  \R^m 
\mid g_j(y)<0 \text{ for some } j \in J \}.
\end{align*}

Recall that we assumed  $Q_r =\Q^n$.
In particular, 
   $O(P(\epsilon))(\R_{>0}) $ is a point.

\begin{lem}\label{lem;standpos;g_i;ENh}
 Let $ P_i \subset \R \cdot Q_i$ ($ 1 \leq i \leq r$)
     be rational polyhedra 
      which are sufficiently small neighborhoods of $l_i$,
      $ \epsilon_i \in \Q_{>0}$ ($ 2 \leq i \leq r$) 
        sufficiently small positive rational  numbers,
and  
$b \in O(P(\epsilon))(\R_{>0}) \times (Z_{(l_1,\dots,l_r),+} \sqcup Z_{(l_1,\dots,l_r),-}) .$
Then there exists  a neighborhood  $U_b \subset T_{P(\epsilon) }(\R_{>0}) \times \R^m$
of $b$ 
such that
\begin{itemize}
  \item 
when $b \in Z_{(l_1,\dots,l_r),+}$, 
 we have $U_b \cap (\R_{>0}^n \times \R^m) \subset Z$, 
and 
\item
when $b \in Z_{(l_1,\dots,l_r),-}$,
 we have  $ U_b \cap Z = \emptyset$.
\end{itemize}
\end{lem}
\begin{proof}
  The assertion easily follows from  \Cref{easy lemma:label}.
\end{proof}

\begin{cor}\label{cor of lem;standpos;g_i;ENh}
\begin{enumerate}
  \item 
    $Z \cap  (  \exp (- P(\epsilon)) \times  Z_{(l_1,\dots,l_r),+}) $
     is
       simple near $O(P(\epsilon)) (\R_{>0}) \times \R^m$, 
  \item we have 
   $$ \overline{Z \cap  ( \exp (- P(\epsilon)) \times  Z_{(l_1,\dots,l_r),+})} 
   \cap (O(P(\epsilon))(\R_{>0})  \times \R^m)
  =   \overline{ Z_{(l_1,\dots,l_r),+}},
   $$
and 
\item we have 
$$\dim   (\overline{Z  \setminus ( \exp (- P(\epsilon)) \times  Z_{(l_1,\dots,l_r),+})} \cap (O(P(\epsilon))(\R_{>0})  \times \R^m) ) 
     \leq  m -1,
   $$
\end{enumerate}
where overlines  are closures in $T_{P(\epsilon)}(\R_{>0}) \times \R^m$.
\end{cor}
\begin{proof}
The assertions immediately follow from \Cref{lem;standpos;g_i;ENh}.
  (In (1), we put $\psi := \Id_{\R^m}$.) 
\end{proof}

\subsection{Proof of the local version}\label{Local case:local}
This subsection is devoted to proving 
the local version (\Cref{local ver of asymp semialg:label}) 
of the main result (\Cref{global restricted semi-alg trop :label}) in this section.

We use notation in Subsection
 \ref{sub:a_local_version_of_the_main_result}.
Let $1 \leq r \leq n$ be an integer, 
and  $l_1, \dots, l_r \in \R^n$ be $\R$-linearly independent elements.
$Q_k$ is
   the minimal $\Q$-vector subspace  of $\Q^n$ such that 
  $\R \langle l_1,\dots, l_k \rangle \subset \R \cdot Q_k$.
  We put $t_r := \dim Q_r$.
  We assume that for any $1 \leq k \leq r-1$, 
  we have $l_{k+1} \notin \R \cdot Q_k$.

  In this section, overlines mean closures.

Let $V \subset \R_{>0}^n \times \R^m$ be a closed semi-algebraic subset of dimension $d$.
For convenience, we recall \Cref{local ver of asymp semialg:label}.

\begin{prp}[{\Cref{local ver of asymp semialg:label}}]\label{re-state local ver of asymp semialg:label}
We assume that  $\pr_{\R^m} (V)  \subset  \R^m$
is bounded,
where $ \pr_{\R^m} \colon 
 \R_{>0}^n 
          \times \R^m
          \to  \R^m $
is the projection.
Then 
for 
 sufficiently small $\epsilon_2,\dots,\epsilon_r \in \Q_{>0}$
 and 
 rational polyhedra 
$P_{i}  \subset \R \cdot Q_i$ ($ 1 \leq i \leq r$)
 which are sufficiently small neighborhoods of $l_i$ in $\R \cdot Q_i$, 
the semi-algebraic subset $V$
is  a finite disjoint union of semi-algebraic subsets of dimension $d$
       simple near $O(P(\epsilon)) (\R_{>0}) \times \R^m$. 
\end{prp}

 We take  rational polyhedra
 $ P_i \subset \R \cdot Q_i$ ($ 1 \leq i \leq r$)
      which are sufficiently small neighborhoods of $l_i$
      and sufficiently small
      $ \epsilon_i \in \Q_{>0}$ ($ 2 \leq i \leq r$)
  such that 
  $$  U:=    \overline{V} \cap (O(P(\epsilon))(\R_{>0})  \times \R^m) 
  \subset O(P(\epsilon))(\R_{>0})  \times \R^m 
     $$
     is of the smallest dimension (see \Cref{general facts concerning phase trop'n:label}),
     where $\overline{V} \subset T_{P(\epsilon)} (\R_{>0}) \times \R^m$ is the closure.
  When $\dim U \leq d - t_r -1$, \Cref{re-state local ver of asymp semialg:label} holds.
  We assume that $\dim U \geq d - t_r$.

By  \Cref{good direction definable :label}, 
  there is 
a linear map 
$$\psi \colon O(P(\epsilon))(\R_{>0})  \times \R^m \subset \R^{n - t_r} \times  \R^m \to \R^{\dim U}$$
whose restriction $\psi|_U$ to $U$ is finite-to-one onto its image.

\begin{rem}
Later, we will take smaller 
  $P = (P_i)_{i=1}^r$
 and 
  $\epsilon = (\epsilon_i)_{i=2}^r$.
  By \Cref{properties of P epsilon :label} and \Cref{general facts concerning phase trop'n:label}, 
  these new choices possibly make $U$ smaller, but do not change $\dim U$.
  In particular, 
  for given $\psi$, 
we can use the same $\psi$ for these new choices.
\end{rem}

The following lemma is very close to \Cref{re-state local ver of asymp semialg:label}, but $ (\Id_{ \exp (- \R \cdot Q_r) } \times \psi) $ is just injective on a dense open semi-algebraic subset of $ V_\alpha$ instead of being 
  a homeomorphism onto its image.

\begin{lem}\label{subdivisions to:label}
\begin{enumerate}
   \item We have $\dim U = d - t_r$.
   \item  There are finitely many closed semi-algebraic subsets $V_\alpha \subset V $ 
such that 
  $V=\bigcup_{\alpha} V_\alpha$,
  and 
 for each $\alpha$, 
 sufficiently small $\epsilon_2,\dots,\epsilon_r \in \Q_{>0}$, 
 and 
 rational polyhedra 
$P_{i}  \subset \R \cdot Q_i$ ($ 1 \leq i \leq r$)
 which are sufficiently small neighborhoods of $l_i$ in $\R \cdot Q_i$,  
 \begin{itemize}
   \item we have 
        $$ \dim (\overline{V_\alpha} \cap (O(P(\epsilon))(\R_{>0})   \times \R^m ) ) \leq d - t_r -1, $$ 
   or 
  \item the restriction of $ (\Id_{ \exp (- \R \cdot Q_r) } \times \psi) $ to a dense open semi-algebraic subset of $ V_\alpha$ 
   is injective.
 \end{itemize}
\end{enumerate}
\end{lem}
\begin{proof}
By \Cref{trivialization definable subset:label}, 
there are finitely many closed semi-algebraic subsets $V_\alpha \subset V$ 
and dense open semi-algebraic subsets $V_\alpha^{\circ} \subset V_{\alpha}$ 
such that $V =\bigcup_\alpha V_\alpha$
and the restriction 
$ \Id_{ \exp (- \R \cdot Q_r) } \times \psi |_{ V_\alpha^{\circ}}$
to $ V_\alpha^{\circ}$
is trivial (\Cref{trivialization definable subset:label}),
i.e., we have 
$$ V_\alpha^{\circ} \cong
 (\Id_{ \exp (- \R \cdot Q_r) } \times \psi) ( V_\alpha^{\circ}) \times T_\alpha$$
for some semi-algebraic set $T_\alpha$.
We may assume that $T_\alpha$ is connected.
Then
it suffices to show that 
for $\alpha$ with 
$$ \dim (\overline{V_\alpha} \cap (O(P(\epsilon))(\R_{>0})   \times \R^m )) \geq d - t_r, $$ 
the image 
 $\Id_{ \exp (- \R \cdot Q_r) } \times \psi(V_\alpha)$
 is of dimension $d$ (which implies that $T_\alpha$ is a point).

For each $\alpha$, 
we put 
  $$ U_\alpha := \overline{V_\alpha} \cap (O(P(\epsilon))(\R_{>0})   \times \R^m ).$$
  Let 
  $Z_{\alpha,k}$ be finitely many semi-algebraic subsets  of 
    the closure 
  $$ \overline{\Id_{ \exp (- \R \cdot Q_r) } \times \psi (V_\alpha)} \subset \exp (- \R \cdot Q_r) \times \R^{\dim U} $$
  of the form 
   $$Z_{\alpha,k} = \{ (x,y) \in \exp (- \R \cdot Q_r) \times \R^{\dim U} \mid f_{\alpha,k,j} (x,y)\geq 0   \ (j \in J_k)  \}$$
   for some polynomials $f_{\alpha,k,j}$
   such that 
   $\overline{\Id_{ \exp (- \R \cdot Q_r)} \times \psi (V_\alpha)} = \bigcup_k Z_{\alpha,k}$.
   We define a polynomial function $g_{\alpha,k,j}$ ($\alpha$, $ k$, and $ j \in J_k$)
     in the same way as $g_j$ (above \Cref{easy lemma:label}),
     and also define 
  $Z_{\alpha,k,(l_1,\dots,l_r), +} $  similarly to $Z_{(l_1,\dots,l_r), +}$ (above \Cref{lem;standpos;g_i;ENh}).
  We assume that $(P_1,\dots,P_r)$
                and $(\epsilon_2,\dots,\epsilon_r)$ are sufficiently small 
      (so that we can apply \Cref{cor of lem;standpos;g_i;ENh}).
  By \Cref{cor of lem;standpos;g_i;ENh}, 
  we have 
  $$ \dim (\psi (U_\alpha) \setminus \bigcup_k Z_{\alpha, k,(l_1,\dots,l_r), +} ) \leq \dim U -1.$$
  Since $\dim \psi (U) = \dim U$, 
  there exists $\alpha_0$ such that $\dim \psi (U_{\alpha_0}) = \dim U$.
  Hence
  the open semi-algebraic subset 
     $Z_{\alpha_0, k_0,(l_1,\dots,l_r), +} \subset \R^{\dim U} $ is non-empty for some $k_0$.
   In particular, 
    by \Cref{lem;standpos;g_i;ENh},
    we have 
    $$  \dim Z_{\alpha_0,k_0} = t_r + \dim U .$$
    Since $\dim U \geq  d - t_r$ and $\dim Z_{\alpha_0,k_0} \leq d$, 
      we have $\dim Z_{\alpha_0,k_0} =d$.
   Hence   $
   (\Id_{ \exp (- \R \cdot Q_r) } \times \psi)
       ( V_{\alpha_0})   $ is of dimension $d$, 
       and 
   we also have $\dim U = d - t_r$. 
   In particular, 
   for  $\alpha$ with $\dim U_\alpha \geq d - t_r$, 
   we have $\dim U_\alpha = d -t_r = \dim U$.
   Hence for such $\alpha$,
   by the same argument, 
   $ 
   (\Id_{ \exp (- \R \cdot Q_r) } \times \psi)
       ( V_{\alpha}) $ is of dimension $d$.
\end{proof}

We also have the following refinement of 
\Cref{subdivisions to:label}. 
We get the injectivity on the whole $\overline{V_\alpha}$.

\begin{cor}\label{subdivisions to 2:label}
There are finitely many  semi-algebraic subsets $V_\alpha \subset V$ 
such that 
  $V= \bigcup_{\alpha} V_{\alpha}$, 
  and 
 for each $\alpha$, 
 sufficiently small $\epsilon_2,\dots,\epsilon_r \in \Q_{>0}$, 
 and 
 rational polyhedra 
$P_{i}  \subset \R \cdot Q_i$ ($ 1 \leq i \leq r$)
 which are sufficiently small neighborhoods of $l_i$ in $\R \cdot Q_i$,  
 \begin{itemize}
   \item we have 
        $$ \dim (\overline{V_\alpha} 
        \cap (O(P(\epsilon))(\R_{>0})   \times \R^m ) )
         \leq d - t_r -1, $$ 
   or 
  \item the restriction $ (\Id_{ T_{P(\epsilon) \subset \R \cdot Q_r }(\R_{>0}) } \times \psi )|_{\overline{V_\alpha}} $ to $\overline{V_\alpha}$ 
   is injective.
 \end{itemize}
  \end{cor}

  \begin{rem}\label{injectivity another P epsilon:label}
    Let $P_{i}'  , P_i$ ($ 1 \leq i \leq r$)
     be rational polyhedra 
      which are neighborhoods of $l_i$ in $\R \cdot Q_i$, 
      and satisfy $P_i' \subset \relint P_i$, 
      and $0< \epsilon_i' < \epsilon_i$ ($ 2 \leq i \leq r$) positive rational numbers.
   Let $\sigma \subset P' (\epsilon') $ be a face, 
   and $0 \leq s \leq r$ such that 
   $$ \relint \sigma \subset 
          \relint P_{\leq s} (\epsilon_{\leq s}) $$
   (\Cref{properties of P epsilon :label}).
  We have a natural map 
  $$ \Phi \colon T_{ P'(\epsilon') } (\R_{>0}) \times \R^m 
     \to 
     T_{ P(\epsilon) } (\R_{>0}) \times \R^m $$
     which (non-canonically) induces 
     a homeomorphism 
  $$  O( \sigma ) (\R_{>0}) \times \R^m 
     \cong 
      \R_{>0}^{\dim Q_s - \dim \sigma}
      \times 
     O( P_{\leq s} (\epsilon_{\leq s}) ) (\R_{>0}) \times \R^m $$
     (\Cref{fibration of O(sigma)(R>0) subcone:label}).
   In particular,  for a semi-algebraic subset $S \subset T_{ P'(\epsilon') } (\R_{>0}) \times \R^m$,  
 \begin{itemize}
     \item the restriction $ (\Id_{ T_{P'(\epsilon') \subset \R \cdot Q_r }(\R_{>0}) } \times \psi )|_{S} $ to $S$ 
          is injective if 
          so is the restriction
           $ (\Id_{ T_{P(\epsilon) \subset \R \cdot Q_r }(\R_{>0}) } \times \psi ) |_{\Phi(S)} $ to $\Phi(S)$,
     \item the maximal dimension of fibers of 
           the restriction $ (\Id_{ T_{P'(\epsilon') \subset \R \cdot Q_r }(\R_{>0}) } \times \psi )|_{S} $ to $S$ 
          is at most 
           the maximal dimension of fibers of 
           $ (\Id_{ T_{P(\epsilon) \subset \R \cdot Q_r }(\R_{>0}) } \times \psi ) |_{\Phi(S)} $ to $\Phi(S)$,
           and 
    \item we have 
    $$ \dim( \overline{S} \cap (O(P' (\epsilon'))(\R_{>0})   \times \R^m ))
       \leq \dim (  \overline{\Phi(S)} \cap (O(P (\epsilon))(\R_{>0})   \times \R^m )).$$
 \end{itemize} 
  \end{rem}

  \begin{proof}
  By proof of \Cref{injective projection:label}, 
  in the second case of \Cref{subdivisions to 2:label}, 
  it suffices to prove that the restriction is finite-to-one instead of being injective, up to a further subdivision.
   By
    \Cref{properties of P epsilon :label} and
    \Cref{injectivity another P epsilon:label}, 
    it suffices to show that 
    there are
  $V_\alpha$,
 $ P_i \subset \R \cdot Q_i$ ($ 1 \leq i \leq r$), 
 and   $ \epsilon_i \in \Q_{>0}$ ($ 2 \leq i \leq r$)
 such that 
 \begin{itemize}
   \item we have 
        $$ \dim (\overline{V_\alpha} 
        \cap (O(P(\epsilon))(\R_{>0})   \times \R^m ) )
         \leq d - t_r -1, $$ 
   or 
  \item the restriction of  $ (\Id_{ T_{P(\epsilon) \subset \R \cdot Q_r }(\R_{>0}) } \times \psi ) $ 
  to $\overline{V_{\alpha}} \cap (O(P_{\leq s}(\epsilon_{\leq s}))(\R_{>0})   \times \R^m )$ 
   is finite-to-one for $0 \leq s \leq r-1$.
 \end{itemize}
 Recall that for $P_i' \subset \relint P_i$ and $\epsilon_i' < \epsilon_i$
   as in \Cref{injectivity another P epsilon:label}, 
   the map $\Phi$ 
   induces a homeomorphism 
   $$\Phi_s \colon O(P'_{\leq s}(\epsilon'_{\leq s}))(\R_{>0})   \times \R^m
     \cong O(P_{\leq s}(\epsilon_{\leq s}))(\R_{>0})   \times \R^m.
   $$
   We have 
   \begin{align*}
    \overline{V}' \cap (O(P'_{\leq s}(\epsilon'_{\leq s}))(\R_{>0})   \times \R^m) 
   \subset  \Phi_s^{-1}(
    \overline{V} \cap (O(P_{\leq s}(\epsilon_{\leq s}))(\R_{>0})   \times \R^m)
   ), 
   \end{align*}
   where $\overline{V}'$
   is the closure in $T_{ P'(\epsilon') } (\R_{>0}) \times \R^m$.

    By \Cref{subdivisions to:label},
    there are 
   $ P_i \subset \R \cdot Q_i$ ($ 1 \leq i \leq r$) 
    and   $ \epsilon_i \in \Q_{>0}$ ($ 2 \leq i \leq r$)
    such that 
    $$ \dim ( \overline{V}  \cap (O(P_{\leq s}(\epsilon_{\leq s}))(\R_{>0})   \times \R^m) ) \leq d - \dim Q_s $$
    for $0 \leq s \leq r-1$.
   We fix $0 \leq s \leq r-1$.
  We take a trivialization 
      $$ \overline{V}  \cap (O(P_{\leq s}(\epsilon_{\leq s}))(\R_{>0})   \times \R^m)  = \bigsqcup_S S $$
         (\Cref{trivialization definable subset:label})
         of the restriction of $\Id_{ T_{ P(\epsilon) \subset \R \cdot Q_r} (\R_{>0})} \times \psi   $ with connected fibers.
  (Of course, we have 
  $$ \overline{V}' \cap (O(P'_{\leq s}(\epsilon'_{\leq s}))(\R_{>0})   \times \R^m)
    \subset \bigsqcup_S \Phi_s^{-1}(S).)$$
   Then 
   it suffices to show that 
   for sufficiently small $P_i' \subset \relint P_i$ and $\epsilon_i' < \epsilon_i$, 
 \begin{itemize}
   \item we have 
        $$ \dim (\overline{\Phi_s^{-1}(S)} 
        \cap (O(P'(\epsilon'))(\R_{>0})   \times \R^m ) )
         \leq d - t_r -1, $$ 
   or 
  \item the restriction of  $ (\Id_{ T_{P'(\epsilon') \subset \R \cdot Q_r }(\R_{>0}) } \times \psi ) $ 
  to $\Phi_s^{-1}(S) $
   is finite-to-one.
 \end{itemize}
    Indeed, 
    by applying \Cref{certain subdivision of semi-algebraic subsets:label} 
    to $\overline{V}' \setminus  (O(P'(\epsilon'))(\R_{>0})   \times \R^m )$,
     the intersection of $\overline{V}'$ with 
      the union of $\Phi_s^{-1}(S)$ over all $S$
      satisfying the first condition, 
     and $\overline{V}' \cap (O(P'(\epsilon'))(\R_{>0})   \times \R^m )$, 
    we can divide $\overline{V}' \setminus  (O(P'(\epsilon'))(\R_{>0})   \times \R^m )$
    into $S_{s,1}$ and $S_{s,2}$
    such that 
     the restriction of
        $\Id_{ T_{ P'(\epsilon') \subset \R \cdot Q_r} (\R_{>0})} \times \psi  $ to $$ S_{s,1} \cap (O(P'_{\leq s}(\epsilon'_{\leq s}))(\R_{>0})   \times \R^m) $$ is finite-to-one, 
      and 
      $$ \dim (\overline{S_{s,2}} \cap (O(P'(\epsilon'))(\R_{>0})   \times \R^m )) \leq d - t_r -1. $$
    Then we just need to take $V=\bigcup_\alpha V_\alpha$
     compatible with $V\cap S_{s,i}$ for all $0 \leq s \leq r-1$ and $i=1,2$.

     We fix $S$ such that the restriction of  $ (\Id_{ T_{P'(\epsilon') \subset \R \cdot Q_r }(\R_{>0}) } \times \psi ) $ 
  to $\Phi_s^{-1}(S) $
   is not finite-to-one. Then we have 
     $$ \dim ( (\Id_{ T_{P'(\epsilon') \subset \R \cdot Q_r }(\R_{>0}) } \times \psi )  (\Phi_s^{-1}(S)) ) \leq d - \dim Q_s-1 .$$
    By \Cref{Pepsilon reduction:label}, 
     we have 
     \begin{align*}
     &  \overline{(\Id_{ T_{P'(\epsilon') \subset \R \cdot Q_r }(\R_{>0}) } \times \psi )  (\Phi_s^{-1}(S))}
        \cap ( O(P'(\epsilon') \subset \R \cdot P'(\epsilon')) (\R_{>0})  \times \R^{d-t_r} )  \\
        \cong & \overline{(\Id_{ T_{P'(\epsilon') \subset \R \cdot Q_r }(\R_{>0}) } \times \psi )  (\Phi_s^{-1}(S))}
        \cap ( O(\pr(P'(\epsilon')) \subset \R \cdot \pr(P'(\epsilon')) ) (\R_{>0})  \times \R^{d-t_r} ). 
     \end{align*}
    Then by applying \Cref{subdivisions to:label} (1), 
       we have 
    \begin{align*}
        & \dim (\overline{(\Id_{ T_{P'(\epsilon') \subset \R \cdot Q_r }(\R_{>0}) } \times \psi )  (\Phi_s^{-1}(S))}
        \cap ( O(\pr(P'(\epsilon')) \subset \R \cdot \pr(P'(\epsilon')) ) (\R_{>0})  \times \R^{d-t_r} )) 
        \\
        \leq &
          d - \dim Q_s -1 - (t_r - \dim Q_s)  = d -t_r -1
    \end{align*}
    for some $ P_i'  \subset P_i$ ($ 1 \leq i \leq r$) 
 and   $ \epsilon_i' \leq \epsilon_i $ ($ 2 \leq i \leq r$).
 (Note that proof of \Cref{subdivisions to:label} (1) does not require the boundedness assumption in \Cref{re-state local ver of asymp semialg:label}.)
 Consequently, 
 since the restriction  
     \begin{align*}
      \overline{\Phi_s^{-1}(S)}
        \cap ( O(P'(\epsilon') ) (\R_{>0})  \times \R^m )  
        \to   O(P'(\epsilon') \subset \R \cdot P'(\epsilon') ) (\R_{>0})  \times \R^{d-t_r}  
     \end{align*}
  of $\Id_{ T_{P'(\epsilon') \subset \R \cdot Q_r }(\R_{>0}) } \times \psi $ is finite-to-one onto its image, 
  we have 
       $$ \dim (\overline{\Phi_s^{-1}(S)}
        \cap ( O(P'(\epsilon') ) (\R_{>0})  \times \R^m ) 
        ) \leq  d -t_r -1. $$
 Thus we have finished proving the assertion.
  \end{proof}

  To prove \Cref{re-state local ver of asymp semialg:label}, 
  by \Cref{subdivisions to 2:label}, 
  it suffices to prove the properness of $\Id_{ T_{P(\epsilon) \subset \R \cdot Q_r} (\R_{>0})  } \times \psi $ on suitable subsets.

  \begin{rem}
  In proof of \Cref{re-state local ver of asymp semialg:label}, 
  we may disregard a semi-algebraic subset $S\subset V$ 
  with $$ \dim (\overline{S} \cap (O(P(\epsilon)) (\R_{>0}) \times \R^m)) \leq d- t_r -1 .$$
  In particular, we may disregard $S$ with $\dim S \leq d-1$ by \Cref{subdivisions to:label} (1). 
  For a subdivision $V=\bigcup_\alpha V_\alpha$ of $V$,
  by taking another subdivision 
$V= \bigcup_\alpha 
 \overline{V_\alpha \setminus \bigcup_{\beta < \alpha} V_\beta}$ 
 for an order of the indices $\alpha$ (where the closures are in $V$), 
we may assume that $ \dim (V_\alpha \cap V_\beta) \leq d-1$ ($\alpha \neq \beta $). 
In particular, it suffices  to prove \Cref{re-state local ver of asymp semialg:label} for $V_\alpha$ of dimension $d$ instead of $V$.
  \end{rem}

\begin{proof}[Proof of \Cref{re-state local ver of asymp semialg:label}]
By 
\Cref{properties of P epsilon :label}, 
\Cref{lem;cptness;S^n-i} (applied to $\R^n / \R \cdot Q_r$), 
and  \Cref{subdivisions to:label} (1),
we may assume, after subdividing $V$,
 that there are
\begin{itemize}
  \item 
$l_{r+1}, \dots, l_{s} $ in $\R^n$, 
 \item $\epsilon_2, \dots,\epsilon_s \in \Q_{>0}$,
 and 
\item 
 rational polyhedra 
$P_{i}  \subset \R \cdot Q_{i}$ ($ 1 \leq i \leq s$)
 which are neighborhoods of $l_i$ in $\R \cdot Q_i$, 
  where $Q_i $ ($r +1 \leq i \leq s$) are defined similarly to $1 \leq i \leq r$, 
\end{itemize}
such that
\begin{itemize}
  \item  for any $r \leq k \leq s-1$, 
  we have $l_{k+1} \notin \R \cdot Q_k$,
  \item for a face $\sigma \subset P_{\leq s}
         ((\epsilon_2,\dots,\epsilon_s ) )$
         containing $P(\epsilon)$, 
         we have 
  \begin{align*}
     \dim (
         \overline{V} \cap (
         O(\sigma )(\R_{>0})  \times \R^m) 
    )  
     \leq   d - \dim \sigma, 
  \end{align*} 
      and 
  \item the closure
 of 
 $(\pr \times \Id_{\R^m}) (V) $
 in 
    $$T_{( \pr(P_{r+1}), \dots, \pr(P_{s}))
         ((\epsilon_{r+2}, \dots \epsilon_{s} ) )}
          (\R_{>0})  \times \R^m
  $$
  is compact,
\end{itemize}
where 
  we put 
  $$\pr \times \Id_{\R^m} \colon \R_{>0}^n \times \R^m 
      \twoheadrightarrow 
       (\R_{>0}^{n}/ \exp (- \R \cdot Q_r)) \times \R^m 
    $$
    the projection.

    Then 
   by taking a unimodular fan structure $\Lambda$ of 
   $\pr (P_{\leq s}  ((\epsilon_2,\dots,\epsilon_s ) )) $
   (and a lifting of each cone in $\Lambda$) and 
a subdivision of $V$ again,
  we may assume that the closure
  $$\overline{(\pr \times \Id_{\R^m}) (V)} 
 \subset 
     \R_{\geq 0}^{n-t_r} \times \R^m
  $$
  is compact
  for some identification 
   $ \R_{>0}^n \cong \exp (- \R \cdot Q_r) \times \R_{>0}^{n-t_r}$
   induced by an isomorphism
  $ \Z^n \cong (\Z^n \cap  Q_r) \times \Z^{n-t_r}$,
  and 
  we have 
  $$\dim ( \overline{V}^{\geq 0} 
    \cap 
     (O( P(\epsilon)  \subset \R \cdot Q_r) (\R_{>0}) \times  (\R_{\geq 0}^{n-t_r}\setminus \R_{>0}^{n-t_r})  \times \R^m))
      \leq d -t_r -1
     ,$$
  where $\overline{V}^{\geq 0}$
  is the closure in 
  $T_{ P(\epsilon)  \subset \R \cdot Q_r} (\R_{>0}) \times  \R_{\geq 0}^{n-t_r}  \times \R^m$.

  We take the linear map
$$\psi \colon O(P(\epsilon))(\R_{>0})  \times \R^m  \to \R^{\dim U}$$
being 
linear 
  with respect to this identification (and denote  its extension by $\psi$).
  Then 
 the restriction $ \Id_{ T_{P(\epsilon) \subset \R \cdot Q_r} (\R_{>0})  } \times \psi |_{\overline{V}^{\geq 0}} $ to $\overline{V}^{\geq 0}$ 
 is proper.
By  \Cref{subdivisions to 2:label}, 
  we may assume that 
 the restriction $ \Id_{ T_{P(\epsilon) \subset \R \cdot Q_r} (\R_{>0})  } \times \psi |_{\overline{V}} $ to $\overline{V}$ 
   is injective,
   where 
  $$ \overline{V} := \overline{V}^{\geq 0} \cap 
     (T_{ P(\epsilon)  \subset \R \cdot Q_r} (\R_{>0}) \times  \R_{> 0}^{n-t_r}  \times \R^m)$$
   is the closure of $V$ in 
  $T_{ P(\epsilon)  \subset \R \cdot Q_r} (\R_{>0}) \times  \R_{> 0}^{n-t_r}  \times \R^m$.
  Then 
  $ \Id_{ T_{P(\epsilon) \subset \R \cdot Q_r} (\R_{>0})  } \times \psi $ restricts to a homeomorphism on
  $$
   \overline{V} \setminus (\Id_{ T_{P(\epsilon) \subset \R \cdot Q_r} (\R_{>0})  } \times \psi )^{-1} (\Id_{ T_{P(\epsilon) \subset \R \cdot Q_r} (\R_{>0})  } \times \psi (C)) $$
   because it is injective and proper onto its image, 
   where we put 
   $$C:=  \overline{V}^{\geq 0} 
    \cap 
     (T_{ P(\epsilon)  \subset \R \cdot Q_r} (\R_{>0}) \times  (\R_{\geq 0}^{n-t_r}\setminus \R_{>0}^{n-t_r})  \times \R^m).$$
We take 
$Z_k $ and $Z_{k,(l_1,\dots,l_r), +}$
similarly to $Z_{\alpha,k}$ and $Z_{\alpha, k,(l_1,\dots,l_r), +}$ in \Cref{subdivisions to:label} (for $V$ instead of $V_{\alpha}$).
Then
$$ (\Id_{ T_{P(\epsilon) \subset \R \cdot Q_r} (\R_{>0})  } \times \psi )^{-1} (\Id_{ T_{P(\epsilon) \subset \R \cdot Q_r} (\R_{>0})  } \times \psi (C)) \cap \overline{V} \cap (O(P(\epsilon))(\R_{>0})  \times \R^m)$$
is of dimension  $ \leq (d -t_r -1)$, 
and 
 for 
 $$b \in \overline{V} \cap (O(P(\epsilon))(\R_{>0})  \times \R^m)
     \setminus (\Id_{ T_{P(\epsilon) \subset \R \cdot Q_r} (\R_{>0})  } \times \psi )^{-1} (\Id_{ T_{P(\epsilon) \subset \R \cdot Q_r} (\R_{>0})  } \times \psi (C)) 
 $$
 with $\psi (b) \in \bigcup_k Z_{k,(l_1,\dots,l_r), +}$, 
  by \Cref{lem;standpos;g_i;ENh} and \Cref{cor of lem;standpos;g_i;ENh},
  there is a neighborhood $U_b$ as in \Cref{dfn like the excep cone:label} (with $\psi_b =\psi$).
\end{proof}

\end{document}